\documentclass[11pt]{article}
\usepackage[T1]{fontenc}
\usepackage{lmodern}
\usepackage[margin=1in]{geometry}
\usepackage{amsmath,amssymb,amsthm}
\usepackage[hidelinks]{hyperref}
\hypersetup{pdftitle={Palette sizes and color multiplicities in set colorings of uniform hypergraphs},
  pdfauthor={Guantao Chen, Qiong Fan, Chunxiang Wang}}
\allowdisplaybreaks
\newtheorem{theorem}{Theorem}
\newtheorem{claim}{Claim}[section]
\newtheorem{corollary}[claim]{Corollary}
\newtheorem{proposition}[claim]{Proposition}
\newenvironment{claimproof}[1]
  {%
   \begin{proof}[Proof of Claim~\ref{#1}]}
  {\end{proof}}

\title{Palette sizes and color multiplicities in set colorings of uniform hypergraphs}
\author{Guantao Chen\thanks{\protect\raggedright Department of Mathematics and Statistics, Georgia State University,
Atlanta, GA 30303, USA. Email: \href{mailto:gchen@gsu.edu}{\texttt{gchen@gsu.edu}}.}
\and Qiong Fan\thanks{\protect\raggedright School of Mathematics and Statistics, Central China Normal University,
Wuhan, China. Email: \href{mailto:xfanqiong@ccnu.edu.cn}{\texttt{xfanqiong@ccnu.edu.cn}}.}
\and Chunxiang Wang\thanks{\protect\raggedright Corresponding author. School of Mathematics and Statistics,
Central China Normal University, Wuhan, China. Email:
\href{mailto:wcxiang@mail.ccnu.edu.cn}{\texttt{wcxiang@mail.ccnu.edu.cn}}.}}
\date{}
\begin{document}
\maketitle

\begin{abstract}
Erd\H{o}s and Gy\'arf\'as proved a power upper bound for graph edge
colorings with at least \(q\) colors on every \(p\)-clique. Chen, Fan
and Wang characterized when the corresponding bound for set colorings
is sharp up to a constant factor. For \(k\ge3\), let \(f_s^{(k)}(n,p,q)\)
be the minimum palette size when each edge of the complete \(k\)-uniform
hypergraph \(K_n^{(k)}\) receives \(s\) colors and every \(p\)-set
spans at least \(q\) distinct colors.

Write \(m=\binom nk\), \(Q=\binom pk\), and \(d=sQ-q\). For \(p=2k\)
and \(d\ge1\), put \(W=d\binom n{2k}\). If
\(\frac{sm}{W}\to\lambda\in(0,\infty)\) as \(n\to\infty\), then
\(
  \frac{f_s^{(k)}(n,2k,q)}{W}
  \longrightarrow \frac{j\lambda-1}{\binom{j+1}{2}},
  \; j=\left\lceil\frac{2}{\lambda}\right\rceil.
\)
In every near-optimal coloring, all but \(o(W)\) color occurrences belong
to matchings of size \(j\) or \(j+1\), and we determine the limiting
proportion of colors of each multiplicity. For finite \(n\), the minimum
is \(sm-W\) whenever \(s\ge\left\lceil\frac{2W}{m}\right\rceil+1\).
For fixed \(p,s,q\) with \(s<q\le sQ\), write
\(\frac{p-k}{d+1}=\frac{a}{t}\) in lowest terms. The minimum palette
and list sizes are both \(\Theta(n^{\frac{a}{t}})\) precisely when
\(a\le k\) and \(t\le s\). At these exponents the list upper bound is
\(C_sn^{\frac{a}{t}}+O(n^{\frac{a}{t}-\varepsilon})\) for some
\(\varepsilon>0\), where
\(C_s=\bigl(\frac{t!\binom{s}{t}}{a!}\bigr)^{\frac{1}{t}}\).
For fixed \(p,d\), the lower and upper limiting coefficients of both
sizes are \(C_s+O_{k,p,d}(s^{1-t})\) as \(s\to\infty\), taking
\(n\to\infty\) first. Finally, for \(d\ge1\) and \(n\ge p\ge k(d+2)\),
the exact saving \(sm-f_s^{(k)}(n,p,q)\) equals the Brown--Erd\H{o}s--S\'os
extremal number \(F_{2k}(n;p,d+1)\) above an explicit threshold for \(s\).

\end{abstract}

\section{Introduction}
Fix integers \(n\ge p>k\ge3\) and \(s\ge1\). Write \([n]=\{1,\ldots,n\}\),
and let \(K_n^{(k)}\) be the complete \(k\)-uniform hypergraph on \([n]\).
For \(P\subseteq[n]\), write \(E(P)=\binom Pk\). Throughout, \(m=\binom nk\)
counts all edges and \(Q=\binom pk\) counts the edges spanned by a \(p\)-set.
An \(s\)-set coloring with palette \([R]\) assigns a set
\(S_e\in\binom{[R]}s\) to each edge \(e\). For \(1\le q\le sQ\), let
\(f_s^{(k)}(n,p,q)\) be the least \(R\) for which there is such an
assignment with \(\bigl|\bigcup_{e\in E(P)}S_e\bigr|\ge q\) for every \(p\)-set \(P\).
If \(q\le s\), giving every edge the same \(s\) colors yields
\(f_s^{(k)}(n,p,q)=s\).

Let \(d=sQ-q\) be the \emph{deficiency}. For a family of edges
\(L\subseteq E(K_n^{(k)})\), the number of color repetitions in \(L\)
is \(\rho(L)=s|L|-\bigl|\bigcup_{e\in L}S_e\bigr|\). If \(r_c(L)\) counts
the edges of \(L\) carrying color \(c\), then
\(\rho(L)=\sum_c(r_c(L)-1)_+\), where \(x_+=\max\{x,0\}\).
Thus \(\rho\) is nondecreasing under inclusion. A coloring is admissible
if and only if \(\rho(E(P))\le d\) for every \(p\)-set \(P\). In particular,
any edge family spanning at most \(p\) vertices has at most \(d\)
repetitions, since its union extends to a \(p\)-set. The
\emph{multiplicity} of a color is the number of edges carrying it.
Summing the multiplicities over all used colors gives \(sm\).

For a hypergraph \(F\), write \(e(F)=|E(F)|\). For simple \(k\)-uniform
hypergraphs \(G\) and \(F\), let \(\ell_s(G,F,q)\) be the least \(R\) such that
whenever each edge \(e\) of \(G\) has a list
\(L_e\) of \(R\) colors, one can select an \(s\)-set \(S_e\subseteq L_e\)
so that the edges of every copy of \(F\) use at least \(q\) distinct
colors. Write \(\ell_s^{(k)}(n,p,q)=\ell_s(K_n^{(k)},K_p^{(k)},q)\).
Taking identical lists gives \(f_s^{(k)}(n,p,q)\le\ell_s^{(k)}(n,p,q)\).

Erd\H{o}s and Gy\'arf\'as~\cite{EG} studied edge colorings of \(K_n\)
in which every \(p\) vertices span at least \(q\) colors. Chen, Fan and
Wang~\cite{CFW} extended this problem to set colorings and determined
when the power upper bound is sharp. With \(n\) fixed and the local
color requirement proportional to \(s\), they also determined the limit
of the minimum palette size divided by \(s\) as \(s\to\infty\)
\cite[Theorem~1.6(i)]{CFW}. Here we let \(n\) tend to infinity and ask
how often each color can occur in a near-optimal coloring of \(K_n^{(k)}\)
when few repetitions are allowed on each \(p\)-set.

When \(p=2k\), the union of two disjoint edges is the unique \(2k\)-set
containing both. Two distinct intersecting edges, however, lie together
in at least \(n-2k+1\) such sets. If the two edges share a color, that
color is repeated in each of these sets. Since each \(2k\)-set allows at
most \(d\) repetitions, summing over all \(2k\)-sets gives an upper bound
of \(W=d\binom n{2k}\) on the total number of repetitions. Suppose that
\(sm/W\to\lambda\in(0,\infty)\) as \(n\to\infty\).
Parts~\textup{(i)} and~\textup{(ii)} of Theorem~\ref{thm:palette}
give the asymptotic minimum palette size and describe how colors are used
in every near-optimal coloring, respectively. Part~\textup{(iii)} concerns
fixed local parameters. As in the graph case~\cite[Theorem~1.5]{CFW},
we first take limits in \(n\) and then estimate the resulting coefficients
as \(s\) grows. For nonnegative integers \(x,i\), we use \(\binom xi=0\)
when \(x<i\) and write \((x)_i=i!\binom xi\) for the falling factorial,
with \((x)_0=1\).

\begin{theorem}\label{thm:palette}
Fix an integer \(k\ge3\), and write \(m=\binom nk\) and \(Q=\binom pk\).
In \textup{(i)} and \textup{(ii)}, take \(n\ge p=2k\) and integers
\(s,d\ge1\) with \(q=sQ-d\ge1\). Here \(Q=\binom{2k}{k}\) and \(W=d\binom n{2k}\).

\textup{(i)} Allow \(s,d\) to depend on \(n\). If \(sm/W\to\lambda\in(0,\infty)\)
as \(n\to\infty\), then for every integer \(j\ge1\) with \(j-1\le2/\lambda\le j\),
\( \lim_{n\to\infty}\frac{f_s^{(k)}(n,2k,q)}{W}
  =\frac{j\lambda-1}{\binom{j+1}{2}}.
\)
For every \(n\ge2k\), \(f_s^{(k)}(n,2k,q)\ge sm-W\), with equality
whenever \(s\ge\lceil2W/m\rceil+1\). If \(\lambda>2\), equality holds
for all sufficiently large \(n\).
When \(n>2k\), a coloring attaining equality uses exactly \(W\) colors
twice, each on two disjoint edges, and every other used color once.
In particular, equality then requires \(s\ge\lceil2W/m\rceil\).

\textup{(ii)} Under the limit assumption in \textup{(i)}, consider any
sequence of admissible colorings using \(f_s^{(k)}(n,2k,q)+o(W)\) colors.
Let \(N_i\) count the colors of multiplicity \(i\). For each \(j\) as in
\textup{(i)},
\[
  \frac{N_j}{W}\longrightarrow\lambda-\frac{2}{j},
  \qquad
  \frac{N_{j+1}}{W}\longrightarrow\frac{2-(j-1)\lambda}{j+1}.
\]
All but \(o(W)\) color occurrences belong to classes that form matchings
of size \(j\) or \(j+1\). At \(\lambda=2/j\), matchings of size \(j+1\)
alone account for all but \(o(W)\) occurrences.

\textup{(iii)} Fix coprime positive integers \(a,t\) with \(a\le k\) and
a positive integer \(z\). Take \(p=k+az\). For each fixed integer \(s\ge t\),
put \(q_s=sQ-tz+1\), \(A_s=(s)_t/a!\), and
\(
  c_s^-=\liminf_{n\to\infty}\frac{f_s^{(k)}(n,p,q_s)}{n^{a/t}},
  \;
  c_s^+=\limsup_{n\to\infty}\frac{\ell_s^{(k)}(n,p,q_s)}{n^{a/t}}.
\)
Then \(A_s/z\le(c_s^-)^t\le(c_s^+)^t\le A_s\), and
\[
 A_s-(c_s^-)^t
 \le \frac{a!\,(k-a)!}{(k+a)!}
 \left(\left\lfloor\frac{tz-1}{s}\right\rfloor (s)_t
       +\bigl((tz-1)\bmod s\bigr)_t\right).
\]
Consequently \(c_s^\pm=A_s^{1/t}+O_{k,a,t,z}(s^{1-t})\) as \(s\to\infty\).
For \(t\ge2\), this gives
\(c_s^\pm=(a!)^{-1/t}\bigl(s-(t-1)/2\bigr)+O_{k,a,t,z}(s^{-1})\).
\end{theorem}

For example, let \(k=3\), \(p=6\), and \(d=1\), so that at most one color
repetition is allowed on any six vertices. Suppose that
\(s\binom n3/\binom n6\to1\). In this case \(\lambda=1\), and we may
take \(j=2\). By Theorem~\ref{thm:palette}\textup{(i)}, the minimum is
\((1/3+o(1))\binom n6\). By part~\textup{(ii)}, in every coloring within
\(o(\binom n6)\) colors of this minimum, all but \(o(\binom n6)\) occurrences
belong to colors used on exactly three pairwise disjoint triples.
With the same \(p=6\) and \(Q=20\), part~\textup{(iii)} gives
\[f_s^{(3)}(n,6,20s-1)\sim\sqrt{s(s-1)/6}\,n^{3/2}\] when \(s\ge2\)
is fixed. Here \(a=3\), \(t=2\), and \(z=1\), so the lower and upper
coefficients coincide.

The proofs of parts~\textup{(i)} and~\textup{(ii)} count pairs of edges once for each color they share. A color
of multiplicity \(r\) contributes \(\binom r2\) pairs. For sufficiently
large \(n\), summing over \(2k\)-sets bounds their total by \(W\).
The slack in the resulting palette bound controls the multiplicities
outside \(\{j,j+1\}\) and the classes containing intersecting edges.
A matching in an auxiliary hypergraph gives the asymptotic upper bound.
For the finite identity, we choose complementary pairs so that each
\(k\)-edge occurs in at most \(s\) of them.

We now fix the deficiency \(d\) and ask how many colors can be saved
for a given \(n\). Assigning a different color to every occurrence
uses \(sm\) colors, so the largest possible saving is
\(sm-f_s^{(k)}(n,p,sQ-d)\). To describe this saving, let
\(F_r(n;p,h)\) denote the maximum size of a family of \(r\)-subsets of
\([n]\) in which the union of any \(h\) distinct members has more than
\(p\) vertices, where \(n\ge p\ge r\) and \(h\ge2\).

Bennett, Cushman and Dudek~\cite{BCD} related graph colorings with
few allowed repetitions to these Brown--Erd\H{o}s--S\'os extremal
numbers. For ordinary \(k\)-uniform hypergraph colorings, Chao, Huang
and Liu~\cite[Theorem~1.3]{CHL} determined the leading term of
\(f_1^{(k)}(n,p,Q-h+1)\) when \(p=k(h+1)\). For graph set colorings,
Chen, Fan and Wang~\cite[Theorem~1.4(i)]{CFW} expressed the minimum
palette size exactly in terms of the ordinary coloring number for
a range of deficiencies. In our applications at \(p=(2k-t)h+t\) with
\(2\le t\le k\), the asymptotic values of \(F_{2k}(n;p,h)\) come from
\cite[Theorem~1.1]{CHL}.

Theorem~\ref{thm:reduction} identifies the maximum number of colors
saved with the extremal number \(F_{2k}(n;p,d+1)\). The connection comes
from a pair of disjoint \(k\)-edges. Giving both edges a color used
nowhere else saves one color and creates a repetition precisely on
those \(p\)-sets that contain their union. To use this construction for
a family of \(2k\)-sets, we must partition its members into pairs of
\(k\)-edges so that each \(k\)-edge occurs in at most \(s\) pairs.

\begin{theorem}\label{thm:reduction}
Let \(k\ge3\) and \(d\ge1\) be integers, put \(h=d+1\), and suppose
\(n\ge p\ge k(h+1)\).
Write \(m=\binom nk\) and \(Q=\binom pk\). Put \(B_k=\tfrac12\binom{2k}{k}\),
\(H=\max\{1,\lceil(2kh-p)/k\rceil\}\), and \(s_0=\lceil(2H+k-1)/(3B_k)\rceil\).
For every integer \(s\ge s_0\),
\[
 f_s^{(k)}(n,p,sQ-d)=sm-F_{2k}(n;p,h)
   =f_{s_0}^{(k)}(n,p,s_0Q-d)+(s-s_0)m .
\]
If \(2H+k-1\le3B_k\), then \(s_0=1\). For \(k=3\) and \(p=3(h+1)\),
the condition \(s\ge s_0\) is equivalent to \(h\le15s\).
If \(p\ge2kh\), then \(F_{2k}(n;p,h)=d\) and
\(f_s^{(k)}(n,p,sQ-d)=sm-d\) for every \(s\ge1\).
\end{theorem}

Section~\ref{sec:palette} proves the three parts of Theorem~\ref{thm:palette}
in order. Section~\ref{sec:uniform-blocks} proves the finite extremal
identity in Theorem~\ref{thm:reduction}.
In Section~\ref{sec:uniform-matching} we fix \(p,s,q\) and determine
when the power upper bound is sharp up to a constant factor. For
graphs, Chen, Fan and Wang~\cite{CFW} showed that the critical
exponents have the form \(1/t\) or \(2/t\), with \(1\le t\le s\). For two
distinct edges \(e,e'\) of \(K_p^{(k)}\), the difference \(|e'\setminus e|\)
can take any value from \(1\) to \(\min\{k,p-k\}\). This gives
additional critical exponents, including \(3/2\) for triples. The proof
also gives the list upper bound used in part~\textup{(iii)} of
Theorem~\ref{thm:palette}, with a polynomial saving in its error term.

\section{Proof of Theorem~\ref{thm:palette}}\label{sec:palette}
For \(p=2k\), we first bound the number of pairs of edges carrying a
common color. An asymptotic packing gives the corresponding upper
bound on the palette size. The slack in the same pair count determines
the multiplicities in a near-optimal coloring. For part~\textup{(iii)},
we count edges whose labels contain a prescribed set of colors.

\begin{proof}[Proof of Theorem~\ref{thm:palette}\textup{(i)}]
Let \(M=\binom n{2k}\), so \(W=dM\). Consider an admissible coloring
with \(R\) used colors, and let \(r_c\) be the multiplicity of color \(c\).
Then \(\sum_c r_c=sm\), summing over the used colors. We first count
pairs of edges sharing a color for finite \(n\) and \(d\).

\begin{claim}\label{cl:pair-budget}
Let \(P_*=\sum_c\binom{r_c}{2}\), and let \(I\) count intersecting
pairs of distinct edges once for each common color. Set \(\beta=1\) if
\(d=1\) and \(\beta=\min\{Q,2\lfloor(d+1)/2\rfloor\}\) otherwise.
Then \((n-2k+1-\beta)I\le\beta(W-P_*)\).
In particular, \(P_*\le W\) when \(n-2k+1\ge\beta\). For \(d=1\) we
have \(P_*+(n-2k)I\le M\) for every \(n\ge2k\).
\end{claim}
\begin{claimproof}{cl:pair-budget}
Fix a \(2k\)-set \(X\) and a color \(c\) occurring on \(v\ge1\) of its
\(k\)-subsets. Within \(X\), the only \(k\)-set disjoint from a given
\(k\)-set \(e\) is \(X\setminus e\). Hence the \(w\) disjoint pairs of
edges carrying \(c\) use \(2w\) distinct edges. We have
\(w\le\lfloor v/2\rfloor\), while \(\binom v2-w\) pairs intersect.
Color \(c\) alone accounts for \(v-1\) local repetitions, so
\(v\le\min\{Q,d+1\}\).

We claim that \(\binom v2-w\le\beta(v-1-w)\). For \(v=1\) both
sides are zero. For \(v=2\) this reads \(1-w\le\beta(1-w)\), with
\(w\in\{0,1\}\) and \(\beta\ge1\). These cases suffice for \(d=1\).
For even \(v\ge4\) and odd \(v\ge3\), respectively, we have
\begin{align*}
 v(v-1-w)-\bigl(\tbinom v2-w\bigr)
     &=(v-1)(v/2-w)\ge0,\\
 (v-1)(v-1-w)-\bigl(\tbinom v2-w\bigr)
     &=(v-2)((v-1)/2-w)\ge0.
\end{align*}
The multiplier on the left in each calculation is \(2\lfloor v/2\rfloor\),
which is at most \(\beta\) since \(v\le\min\{Q,d+1\}\). Also \(v-1-w\ge0\).
Let \(U_X\) and \(I_X\) count the disjoint and intersecting pairs in \(X\),
respectively, each with its common color specified. Summing the local
inequality over \(c\) gives \(I_X\le\beta(\rho(E(X))-U_X)\le\beta(d-U_X)\).
Each disjoint pair contributes to exactly one \(U_X\), since its union
has size \(2k\). The union of an intersecting pair is contained in some
\((2k-1)\)-set, which has \(n-2k+1\) extensions to a \(2k\)-set.
It follows that \(\sum_X U_X=P_*-I\) and \(\sum_X I_X\ge(n-2k+1)I\).
Summing the upper bound for \(I_X\) now gives
\((n-2k+1)I\le\beta(W-P_*+I)\). Rearranging proves the first bound.
If \(n-2k+1\ge\beta\), its left side after rearrangement is nonnegative,
so \(P_*\le W\). For \(d=1\), substituting \(\beta=1\) and \(W=M\)
gives the stated inequality for every \(n\ge2k\).
\end{claimproof}

For each positive integer \(j\), the identity
\(\binom r2-jr+\binom{j+1}{2}=(r-j)(r-j-1)/2\) holds for every \(r\).
Sum it over the \(R\) used colors, use \(\sum_c r_c=sm\), and add
\(W-P_*\) to obtain
\[
 \binom{j+1}{2}R-j\,sm+W
    = W-P_*+\frac12\sum_c(r_c-j)(r_c-j-1).
\]
The products are nonnegative because the \(r_c\) are integers.
By Claim~\ref{cl:pair-budget}, \(W-P_*\ge0\) as soon as \(n-2k+1\ge Q\),
independently of \(d\). Taking a minimum-palette coloring for each \(n\),
dividing by \(W\), and using \(sm/W\to\lambda\), we obtain the lower
bound \(L_j=(j\lambda-1)/\binom{j+1}{2}\) on the lower limit for
every \(j\ge1\). Since
\(L_j-L_{j+1}=2(j\lambda-2)/(j(j+1)(j+2))\), the values increase
until \(j\lambda\ge2\) and then decrease. A maximum is attained at
\(j=\lceil2/\lambda\rceil\). If \(\lambda=2/j\), the two choices
\(j\) and \(j+1\) give the same value.

For the upper bound, first take \(d=1\). For each edge \(e\), index
its \(s\) color positions by \((e,1),\ldots,(e,s)\). We call each such
position a slot. We construct colorings by packing the following configurations.
\begin{claim}\label{cl:mixed-classes}
Fix \(j\ge1\) and nonnegative integers \(x,y\). Set
\(A=jx+(j+1)y\) and \(B=\binom j2x+\binom{j+1}{2}y\).
If \(B>0\) and \(sm/M\to A/B\), there is an admissible coloring
with deficiency one using at most \(((x+y)/B+o(1))M\) colors.
\end{claim}
\begin{claimproof}{cl:mixed-classes}
Use the \(sm\) slots and the \(M\) sets of size \(2k\) as two disjoint types
of vertices of an auxiliary hypergraph. Choose \(A\) pairwise disjoint
\(k\)-edges, one slot on each, and partition the edges into \(x\) groups
of size \(j\) and \(y\) groups of size \(j+1\). Take as one auxiliary
edge the set of these \(A\) slots together with the \(B\) unions of
pairs from a common group. The chosen \(k\)-edges are disjoint, so
each pair union contains exactly the two chosen edges that formed it.
The slots identify all \(A\) chosen edges. Joining two of them when
their union is recorded recovers a disjoint union of cliques, one
per group, including a single vertex for each group of size one.
Thus permutations within or among the groups give the same auxiliary
edge. We take each resulting edge once, obtaining a simple
\((A+B)\)-uniform hypergraph.

Permutations of \([n]\) and independent permutations of the slots on
each \(k\)-edge act transitively on the slots and on the \(2k\)-sets.
All slots have one common degree and all \(2k\)-sets have another.
Every auxiliary edge contains \(A\) slots and \(B\) sets. Counting incidences
shows that the degree of a \(2k\)-set divided by that of a slot is
\(Bsm/(AM)\to1\). Thus every degree is \((1+o(1))\Delta\), where
\(\Delta\) is the maximum degree. Also \(s\to\infty\), since \(M/m\)
has order \(n^k\). For \(n\ge kA\), choose a partition of a prescribed
\(2k\)-set into two \(k\)-sets and put them in one group of size at
least two. Such a group exists because \(B>0\). Complete the choice
using vertices outside that \(2k\)-set. Varying the slot on each chosen edge gives
\(s^A\) distinct auxiliary edges, so \(\Delta\to\infty\).

The codegree of two distinct auxiliary vertices is the number of
auxiliary edges containing them both. Dividing it by the degree of
one vertex gives the conditional probability that an edge through
that vertex also contains the other. Two slots on the same \(k\)-edge
have codegree zero. For slots on different \(k\)-edges, once the
underlying \(k\)-edges are chosen, the slot on the second edge is
uniform among its \(s\) positions. The conditional probability is
therefore at most \(1/s\). Conditioning on a prescribed \(2k\)-set
gives the same bound for any prescribed slot. Finally, condition on a
\(2k\)-set \(X\) and consider a distinct \(2k\)-set \(Y\). Fix a vertex
of \(Y\setminus X\). For \(Y\) to occur, this vertex must be among the
\(kA-2k\) chosen vertices outside \(X\). Permutations fixing \(X\)
make these vertices uniform outside \(X\), so the probability is at most
\((kA-2k)/(n-2k)\). These probability bounds show that the maximum
pair codegree is \(o(\Delta)\).

By the Pippenger--Spencer theorem~\cite{PS}, the auxiliary hypergraph
has a proper edge coloring with \((1+o(1))\Delta\) colors. Its uniformity
\(A+B\) is fixed, its minimum degree is \((1+o(1))\Delta\), and its
maximum pair codegree is \(o(\Delta)\). The sum of its vertex degrees
is \((1+o(1))\Delta(sm+M)\). Within each color class the edges are disjoint,
so their total number of incidences is the number of vertices they cover.
Averaging over the color classes gives a matching missing \(o(sm+M)=o(M)\)
vertices, since \(sm/M\to A/B\). In particular, it misses \(o(M)\) slots
and \(o(M)\) of the \(2k\)-sets. Each matching edge covers exactly \(B\)
such sets, so the matching has \(M/B+o(M)\) edges.

Assign distinct colors to all groups in the auxiliary edges of the
matching. For each group, place its color in the selected position
on each of its \(k\)-edges. Give each uncovered position a color used
nowhere else. Since the auxiliary edges form a matching, each covered
position is filled exactly once. Each group uses at most one position
on any given \(k\)-edge, so every \(k\)-edge receives \(s\) distinct
colors. The matching has \(\frac{M}{B}+o(M)\) edges, each containing
\(x+y\) groups, and leaves \(o(M)\) positions uncovered. Hence the
coloring uses \(\bigl(\frac{x+y}{B}+o(1)\bigr)M\) colors.

Fix a \(2k\)-set \(X\). A color can repeat in \(X\) only if two
\(k\)-edges of its group lie in \(X\). These edges are disjoint and
therefore partition \(X\). Their union \(X\) is recorded as a vertex
of the corresponding auxiliary edge. At most one edge of the matching
contains this vertex. Within that auxiliary edge, all selected
\(k\)-edges are pairwise disjoint, so at most one pair partitions \(X\).
This pair belongs to a single group. Thus \(X\) has at most one color
repetition, as required.
\end{claimproof}

If \(\lambda=A/B\), the identity \(jA-B=\binom{j+1}{2}(x+y)\)
shows that the number of colors in Claim~\ref{cl:mixed-classes}
meets the lower bound. For \(j\ge2\), taking \(y=0\) gives the ratio
\(2/(j-1)\), and taking \(x=0\) gives \(2/j\). Between them, \(A/B\)
is the weighted average of these values with weights
\(\binom j2x\) and \(\binom{j+1}{2}y\). Positive rational values of
\(x/y\) give a dense set of ratios in this interval. For \(j=1\)
the ratios are \(2+x/y\) with \(y\ge1\), dense in \([2,\infty)\)
and including 2.

All finite endpoints are therefore covered. For any remaining
\(\lambda\), take realizable ratios \(\lambda'<\lambda\) in its interval.
For each fixed \(\lambda'\), set \(s'=\lfloor \lambda'M/m\rfloor\). Because
\(m/M\to0\), we have \(s'm/M\to \lambda'\), and \(s'\le s\) eventually.
Apply the claim to \(s'\), then give each of the \(s-s'\) remaining
positions on each edge its own color. These \((s-s')m\) new colors
do not add a repetition, and \((s-s')m/M\to\lambda-\lambda'\). Hence
\[
 \limsup_{n\to\infty}\frac{f_s^{(k)}(n,2k,sQ-1)}{M}
 \le \frac{j\lambda'-1}{\binom{j+1}{2}}+\lambda-\lambda'.
\]
First taking the upper limit at fixed \(\lambda'\), then letting
\(\lambda'\uparrow\lambda\), proves the upper bound for \(d=1\).

For general \(d=d(n)\), write \(s=d\,s'+r\) with \(0\le r<d\).
Then \(0\le sm/(dM)-s'm/M=rm/(dM)<m/M\to0\), so \(s'm/M\to\lambda\).
In particular \(s'\to\infty\). Take \(d\) copies, on disjoint palettes,
of an optimal coloring with \(s'\) colors per edge and deficiency one.
On each edge take the union of its \(d\) labels and add \(r\) private
colors. The labels now have size \(s\), and disjointness of the palettes
makes the local repetition counts additive. Each \(2k\)-set thus has at
most \(d\) repetitions. The palette size is \(d f_{s'}^{(k)}(n,2k,s'Q-1)+rm\).
After division by \(dM\), the first term has the limit just obtained,
and \(rm/(dM)<m/M\to0\), regardless of how \(d\) varies.

For the finite assertion we count the repetitions of one color over
all \(2k\)-sets. Let \(v_c(X)\) be the number of edges in \(X\) carrying
\(c\), and put \(T_c=\sum_{X\in\binom{[n]}{2k}}(v_c(X)-1)_+\).
Fix one edge \(e_0\) carrying \(c\). For \(X\supseteq e_0\) we have
\((v_c(X)-1)_+=v_c(X)-1\), which counts the other edges of color
\(c\) contained in \(X\). Interchanging the sums over these edges and
over \(X\) gives
\[
 T_c\ \ge\
 \sum_{\substack{e\ne e_0\\ c\in S_e}}
 \binom{n-|e\cup e_0|}{\,2k-|e\cup e_0|\,}
 \ \ge\ r_c-1 .
\]
The second inequality uses \(n\ge2k\), so each \(e\cup e_0\) has at
least one extension. Now \(\sum_c(r_c-1)=sm-R\), whereas
\(\sum_c T_c=\sum_X\rho(E(X))\le dM=W\). This proves the finite lower
bound \(R\ge sm-W\) even for values of \(n\) at which the asymptotic
pair bound need not apply.

Suppose \(n>2k\) and \(sm-R=W\). Then \(T_c=r_c-1\) for every used color
and every \(2k\)-set has exactly \(d\) repetitions. If two edges of color
\(c\) intersect, taking one as \(e_0\) makes the corresponding term
at least \(n-2k+1\ge2\), while every other term is at least one.
This contradicts \(T_c=r_c-1\). Thus the edges carrying \(c\) form a
matching. A \(2k\)-set contains at most two edges of this matching,
and each pair determines its own \(2k\)-set. Hence
\(\binom{r_c}{2}=T_c=r_c-1\) and \(r_c\in\{1,2\}\).
Exactly \(W\) colors occur twice, with \(d\) such pairs on each
\(2k\)-set. Their \(2W\) occurrences give \(s\ge\lceil 2W/m\rceil\).
When \(n=2k\), the only local condition concerns the entire hypergraph.
At least \(R_0=\max\{s,q\}\) colors are necessary. Enumerate the
\(sQ\) positions from 0 to \(sQ-1\), keeping the \(s\) positions of
each edge consecutive. Give position \(i\) color \(1+(i\bmod R_0)\).
The \(s\) colors on each edge are distinct because \(s\le R_0\), and
all \(R_0\) colors occur because \(R_0\le sQ\). Thus the minimum is
\(R_0\). Here \(W=d\) and \(m=Q\), so it equals \(sm-W=q\) precisely
when \(d\le s(Q-1)\).

Our construction chooses complementary pairs on every \(2k\)-set. The
rounding argument below is the partition matroid case
of the upper degree bound of Kir\'aly, Lau and Singh~\cite[Theorem~2]{KLS}.
Each choice belongs to the two degree constraints at its endpoints.

\begin{claim}\label{cl:round-pairs}
For each index \(i\) in a finite set, let \(\mathcal P_i\) be a nonempty
family of pairs from a finite set \(V\). Suppose nonnegative weights
\(x_{i,P}\) sum to one for each \(i\) and the total weight on pairs
containing \(v\) is at most an integer \(b_v\) for each \(v\in V\). We can
choose one pair per index so that at most \(b_v+1\) chosen pairs
contain \(v\), counting pairs with their indices.
\end{claim}
\begin{claimproof}{cl:round-pairs}
Start with the polytope given by \(x_{i,P}\ge0\),
\(\sum_{P\in\mathcal P_i}x_{i,P}=1\) for each \(i\), and
\(\sum_{i,P:\,v\in P}x_{i,P}\le b_v\) for each \(v\).
It is nonempty by hypothesis and bounded by the choice equations.
At each step take an extreme point of the current polytope.
Permanently delete variables of weight zero. If a variable has
weight one, fix that pair, remove its index, and decrease by one
the active bounds at its two endpoints. All other variables for
that index had weight zero. The restriction of the current point is
feasible after these operations and all residual bounds are integers.
Continue with a new extreme point whenever a variable or index has
been removed.

It remains to justify a step when all \(N>0\) variables are strictly
fractional. Let \(g\) be the number of choice equations, \(T\) the set
of tight active degree constraints, and \(F_v\) the set of remaining
variables whose indexed pairs contain \(v\).
The rows of the choice equations and of the tight active degree
constraints must together have rank \(N\). Otherwise a nonzero vector
in their common nullspace could be added to and subtracted from the
point in sufficiently small multiples, preserving positivity and all
slack inequalities. This would contradict extremality. In particular
\(g+|T|\ge N\). Suppose that \(|F_v|\ge b_v+2\) for every \(v\in T\),
where \(b_v\) denotes the residual bound. Tightness gives
\(b_v=\sum_{x\in F_v}x\), and the choice equations give \(\sum_x x=g\).
Consequently
\[
 2|T|\le\sum_{v\in T}(|F_v|-b_v)
 =\sum_x d_T(x)(1-x)\le2\sum_x(1-x)=2(N-g)\le2|T|,
\]
where \(d_T(x)\le2\) is the number of endpoints of the pair for \(x\)
that lie in \(T\). Both ends of this chain are equal, so
\(g+|T|=N\). Because every \(1-x>0\), equality also forces
\(d_T(x)=2\) for every variable. In the constraint matrix the sum of
the tight degree rows is then twice the sum of the choice rows,
coordinate by coordinate. These \(N\) rows cannot have rank \(N\).
Thus some tight row has \(|F_v|\le b_v+1\).
Drop this row. The number of choices already fixed at \(v\) equals its
original bound minus the residual bound \(b_v\). At most \(|F_v|\le b_v+1\)
further choices can use \(v\), so its final load is at most its original
bound plus one. Dropping the row preserves feasibility. Each step removes
a variable, an index or a row, so the procedure terminates with one choice
for every index.
\end{claimproof}

Apply the claim with \(V=E(K_n^{(k)})\) and one index per copy of
each \(2k\)-set, taking \(d\) copies of each. For a copy of \(X\) the
available pairs are its \(B_k=\tfrac12\binom{2k}{k}\) partitions into
complementary \(k\)-sets. Give every partition weight \(1/B_k\).
A fixed \(k\)-edge \(e\) lies in \(\binom{n-k}{k}\) sets \(X\).
For each such \(X\), exactly one partition uses \(e\), so the fractional
load is \(d\binom{n-k}{k}/B_k\) at every edge. Its value also follows
by summing the loads over all \(m\) edges. Each of the \(dM\) indices
contributes two units, so the common load is \(\mu=2W/m\).

Use the integer bound \(b_e=\lceil\mu\rceil\) at every edge.
Claim~\ref{cl:round-pairs} gives choices with load at most
\(\lceil\mu\rceil+1\). If \(s\ge\lceil\mu\rceil+1\), assign a
distinct color to each chosen pair and fill the unused positions with
private colors. Two copies of the same pair receive distinct colors.
Each of the \(d\) pairs chosen on \(X\) contributes one repetition
there, and no pair chosen on another \(2k\)-set contributes to \(X\).
The saving is exactly \(dM=W\), which attains the finite lower bound.
If \(\lambda>2\), then \(s/\mu\to\lambda/2>1\) and
\(\mu=2dM/m\to\infty\), so this sufficient condition holds eventually.

For \(n>2k\), the only capacity left undecided by these bounds is
\(s=\lceil\mu\rceil\). When \(B_k\mid d\),
use each partition exactly \(d/B_k\) times on each \(2k\)-set. Every
\(k\)-edge then has integral load \(\mu\), so equality holds also at
\(s=\mu\).
\end{proof}

The lower-bound argument above also controls the color classes of
a near-optimal coloring. Its slack has two nonnegative terms, one
for unused capacity in the pair count and one for multiplicities
outside the two adjacent sizes.

\begin{proof}[Proof of Theorem~\ref{thm:palette}\textup{(ii)}]
Let \(R\) be the number of colors used, and let \(r_c\) be the multiplicity
of each used color \(c\). Take \(\beta,I,P_*\) from Claim~\ref{cl:pair-budget}.
For \(j\ge1\), put \(g_j(r)=\tfrac12(r-j)(r-j-1)\) and \(G_j=\sum_c g_j(r_c)\).
For integral \(r\), we have \(g_j(r)\ge0\), with equality precisely when
\(r\in\{j,j+1\}\). Since \(N_r\) counts the colors of multiplicity \(r\),
\(R=\sum_{r\ge1}N_r\), \(sm=\sum_{r\ge1}rN_r\), and
\(G_j=\sum_{r\ge1}g_j(r)N_r\).
If \(\sigma_j=\binom{j+1}{2}R-j\,sm+W\), the identity used in the
palette lower bound gives \(\sigma_j=(W-P_*)+G_j\).

\begin{claim}\label{cl:finite-stability}
Suppose \(n-2k+1>\beta\). In any admissible coloring,
\(\lvert N_j-((j+1)R-sm)\rvert\le2G_j\) and
\(\lvert N_{j+1}-(sm-jR)\rvert\le2G_j\).
If \(E_j\) counts the color occurrences outside classes forming matchings
of size \(j\) or \(j+1\), then
\[
 E_j\le (j+2)G_j+
 \frac{(j+1)\beta}{n-2k+1-\beta}(W-P_*)
 \le \max\left\{j+2,\frac{(j+1)\beta}{n-2k+1-\beta}\right\}\sigma_j.
\]
\end{claim}
\begin{claimproof}{cl:finite-stability}
Claim~\ref{cl:pair-budget} and \(n-2k+1>\beta\) give \(W-P_*\ge0\).
For \(r\le j-1\), putting \(x=j-r\) gives \(2g_j(r)=x(x+1)\)
with \(x\ge1\). For \(r\ge j+2\), put \(x=r-j-1\) to obtain
the same expression. In both cases
\(\max\{|r-j|,|r-j-1|\}=x+1\le2g_j(r)\).
We also have \(r\le(j+2)g_j(r)\). For \(r\le j-1\) this follows
from \(g_j(r)\ge1\), and for \(r\ge j+2\) it follows from
\(r=j+1+x\le(j+2)x\) and \(g_j(r)\ge x\).

In \((j+1)R-sm=\sum_r(j+1-r)N_r\), the coefficients of \(N_j\)
and \(N_{j+1}\) are 1 and 0. In \(sm-jR=\sum_r(r-j)N_r\), they are
0 and 1. Subtracting from \(N_j\) and \(N_{j+1}\), respectively,
leaves sums over \(r\notin\{j,j+1\}\) with coefficients \(r-j-1\)
and \(j-r\). Taking absolute values gives the first two inequalities.

A class of multiplicity outside \(\{j,j+1\}\) contributes all
\(r\) of its occurrences to \(E_j\). Summing the bound on \(r\)
gives at most \((j+2)G_j\) occurrences of this kind.
Among the classes of size \(j\) or \(j+1\), each class that fails to
be a matching contains an intersecting pair bearing its color.
Counting one such pair for each class bounds the number of classes
by \(I\), even if the same pair carries several colors.
They contribute at most \((j+1)I\) occurrences. Substitute
\(I\le\beta(W-P_*)/(n-2k+1-\beta)\) from Claim~\ref{cl:pair-budget}
and use \(\sigma_j=(W-P_*)+G_j\) to obtain the two bounds on \(E_j\).
\end{claimproof}

Fix \(j\) with \(j-1\le2/\lambda\le j\), and put
\(L=(j\lambda-1)/\binom{j+1}{2}\).
Theorem~\ref{thm:palette}\textup{(i)} gives
\(f_s^{(k)}(n,2k,sQ-d)/W\to L\), with the same value for either
allowed index at a shared endpoint. The near-optimality assumption gives
\(R=f_s^{(k)}(n,2k,q)+o(W)\), hence \(R/W\to L\). As \(sm/W\to\lambda\),
we have \(\sigma_j/W\to\binom{j+1}{2}L-j\lambda+1=0\).
Since \(\beta\le Q\) and \(k\) is fixed, the finite claim applies
eventually. Both \(G_j\) and \(W-P_*\) are then between zero and
\(\sigma_j\), and the multiplier of \(\sigma_j\) in the claim is
bounded. Consequently \(G_j=o(W)\) and \(E_j=o(W)\).

Dividing the first two inequalities of Claim~\ref{cl:finite-stability}
by \(W\) gives the limits \((j+1)L-\lambda=\lambda-2/j\) and
\(\lambda-jL=(2-(j-1)\lambda)/(j+1)\).
Here \(L>0\), so division by \(L\) gives the proportions among
the \(R\) used colors. For every other multiplicity \(i\) we have
\(iN_i\le E_j=o(W)\), giving limiting proportion zero.
At \(\lambda=2/j\), the first limit is zero.
The \(N_j\) classes of size \(j\) account for \(jN_j=o(W)\)
occurrences, and all occurrences outside the two matching sizes
already total \(o(W)\). This leaves only matchings of size \(j+1\)
for all but \(o(W)\) occurrences.
\end{proof}

When \(j-1<2/\lambda<j\), both multiplicities have positive limiting
proportions.

For example, take \(k=3\), \(p=6\), \(d=1\), and
\(s\binom n3/\binom n6\to3/2\). The minimum palette size is
\((2/3+o(1))\binom n6\). Every coloring within \(o(\binom n6)\) colors
of this minimum has \((1/2+o(1))\binom n6\) colors used twice and
\((1/6+o(1))\binom n6\) colors used three times.

We now fix \(p\) and \(s\) for the limit in Theorem~\ref{thm:palette}\textup{(iii)}.
The deficiency is \(tz-1\), which can be zero. We count the \(k\)-edges
whose labels contain a prescribed set of \(t\) colors.

\begin{proof}[Proof of Theorem~\ref{thm:palette}\textup{(iii)}]
Put \(u=k-a\) and \(K=\binom ku\), the number of \(u\)-sets in a \(k\)-edge.
Fix an admissible coloring with a common palette of \(R\) colors.
For each \(T\in\binom{[R]}t\), let \(H_T\) be the \(k\)-uniform hypergraph
on \([n]\) whose edges are the \(k\)-edges with \(T\subseteq S_e\).
If \(z+1\) of its edges spanned at most \(p\) vertices, each of the
\(t\) colors of \(T\) would contribute at least \(z\) repetitions
on the same \(p\)-set. This would exceed \(sQ-q_s=tz-1\).
The \(u\)-shadow of an edge family consists of the \(u\)-sets contained
in its edges. We bound the overlaps in this shadow for each \(H_T\) and
then sum over the choices of \(T\).

\begin{claim}\label{cl:coeff-shadow}
For each \(T\) one can choose a forest with vertex set \(E(H_T)\) and
\(L_T\) edges, each joining two \(k\)-edges that meet in at least \(u\)
vertices, such that
\[
 K e(H_T) \le \binom nu + Kz\binom n{u-1} + L_T
 \quad (u\ge1), \qquad e(H_T)\le 1+L_T \quad (u=0).
\]
\end{claim}
\begin{claimproof}{cl:coeff-shadow}
Suppose first that \(u\ge1\). Form the intersection graph on \(E(H_T)\)
in which two \(k\)-edges are adjacent if they share at least \(u\)
vertices. A connected collection can be ordered from any specified
first edge by taking parents before children in a spanning tree.
The first \(k\)-edge contains \(a+u\) vertices and every later edge
adds at most \(a=k-u\) vertices. Thus the first \(j\) edges span at
most \(aj+u\) vertices. A component of size at least \(z+1\) would
therefore give \(z+1\) edges on at most \(a(z+1)+u=p\) vertices.
Every component has at most \(z\) edges of \(H_T\).

Consider a component of \(b\) edges spanning at most \(ab+u-1\)
vertices. Assign it one \((u-1)\)-set \(X\) in one of its edges.
Each such component contributes at most \(ab\) vertices outside its
assigned set. We claim that the components assigned to a given \(X\)
have at most \(z\) edges altogether. Otherwise, take whole components
until the next would bring the count to at least \(z+1\). From that
next component take exactly the number of edges still needed, in a
connected ordering starting at an edge containing \(X\). If \(j\)
edges are taken from it, they contribute at most \(aj+1\) vertices
outside \(X\). The \(z+1\) distinct edges selected thus span at most
\((u-1)+a(z+1)+1=p\) vertices. This contradicts the property of
\(H_T\). There are at most \(\binom n{u-1}\) possible assigned sets,
so these components together have at most \(z\binom n{u-1}\) edges.
The same count applies for \(u=1\), when \(X=\varnothing\).

Every other component of \(b\) edges spans exactly \(ab+u\) vertices.
In a connected ordering, an increment smaller than \(a\) at any step
would make that total smaller. Thus every edge after the first has
exactly \(u\) vertices in the preceding union. Its parent in the spanning
tree contains all \(u\) of them. Their set is therefore in the earlier
shadow, and every other \(u\)-subset of the new edge contains
a new vertex. The first edge contributes \(K\) shadow sets and each
later edge contributes \(K-1\), for a total of \(Kb-(b-1)\).

Take a spanning tree in each of these components and record its
\(b-1\) edges as indexed links \((T,\{e,e'\})\). Leave the vertices
from the previously counted components isolated in the forest.
Distinct components have disjoint \(u\)-shadows, since a shared
\(u\)-set would join two of their edges. Consequently the sum of
\(Kb-(b-1)\) over the tree components is at most \(\binom nu\).
Restoring the \(L_T\) tree edges and allowing \(K\) per edge of the
other components proves the asserted bound.

If \(u=0\), then \(a=k\) and \(p=k(z+1)\). Any \(z+1\) edges span
at most \(p\) vertices, so \(e(H_T)\le z\). If \(e(H_T)>0\), take a
tree on all \(e(H_T)\) edges viewed as vertices. It records
\(L_T=e(H_T)-1\) links, and intersection in at least zero vertices
is automatic. For \(e(H_T)=0\), take the empty forest.
\end{claimproof}

\begin{claim}\label{cl:coeff-links}
The total number \(L=\sum_T L_T\) of indexed links satisfies
\(L\binom{k+a}k\le m\bigl(v\binom st+\binom wt\bigr)\), where
\(tz-1=vs+w\) and \(0\le w<s\).
\end{claim}
\begin{claimproof}{cl:coeff-links}
For every indexed link \((T,\{e,e'\})\), choose one \((k+a)\)-set
containing \(e\cup e'\) and call it its block. Such a choice exists
because \(|e\cup e'|\le2k-u=k+a\le p\le n\). Different links may
choose the same block. Fix \(Y\in\binom{[n]}k\), and retain the links
whose blocks contain \(Y\). Let \(G_Y\) be the simple graph on their
incident \(k\)-edges, joining two whenever a retained link joins
them. Multiple indices \(T\) for the same pair give just one edge of
\(G_Y\). We keep all the indices when we count links below.

Suppose \(G_Y\) contains a forest of \(z\) edges. Discard its isolated
vertices and choose one witnessing link per edge. Each chosen block
contains \(Y\) and has \(a\) vertices outside \(Y\), so their union
has at most \(k+az=p\) vertices. Root each tree and expose its vertices in
parent-before-child order. Each nonroot vertex represents a distinct
\(k\)-edge, and its label repeats at least the \(t\) colors of the
link to its parent. Charging the repetitions to the child counts no occurrence twice,
even if the same color occurs in several trees.
The \(z\) nonroot vertices give at least \(tz\) repetitions on at
most \(p\) vertices, a contradiction.

If \(G_Y\) is nonempty, let a spanning forest have \(r\) edges.
We have \(r\le z-1\), since any \(z\) edges of a larger forest would
give the forbidden forest. Every vertex is incident with a forest
edge because \(G_Y\) has no isolated vertices. The \(r\) witnessing
blocks therefore contain all \(k\)-edges represented in \(G_Y\).
They span at most \(k+ar\le p\) vertices, so admissibility bounds
the repetitions on all these \(k\)-edges together by \(tz-1\).
Order these \(k\)-edges arbitrarily, and let \(b_i\) count the colors
of label \(i\) that have appeared in earlier labels. Every occurrence
after the first occurrence of its color is counted once. Hence
\(0\le b_i\le s\) and \(\sum_i b_i\le tz-1\).

For each \(T\), let \(m_T\) be the number of labels in this order
containing \(T\). The retained links with index \(T\) form a subforest
of the forest in Claim~\ref{cl:coeff-shadow} on at most \(m_T\)
vertices. They number at most \((m_T-1)_+\).
The sum \(\sum_T(m_T-1)_+\) counts every occurrence of a \(t\)-set
in a label after its first occurrence as a set. At label \(i\), all
colors of each such \(T\) are among the \(b_i\) previously seen
colors, so there are at most \(\binom{b_i}{t}\) choices. Thus the
number \(L_Y\) of retained indexed links satisfies
\[
 L_Y\le\sum_T(m_T-1)_+\le\sum_i\binom{b_i}{t}
     \le v\binom st+\binom wt .
\]
For the last inequality, append zero entries if necessary and increase
entries up to \(s\) until their sum is \(tz-1\). This preserves the
upper bound \(s\) on each entry and can only increase the binomial sum.
If \(0<x\le y<s\) are two entries, transferring one unit from \(x\)
to \(y\) changes that sum by
\(\binom y{t-1}-\binom{x-1}{t-1}\ge0\).
Continue with the same two entries until one reaches \(0\) or \(s\),
and then choose another pair. Each such step reduces the number of entries
strictly between \(0\) and \(s\). The final positive entries consist of
\(v\) copies of \(s\) and, if \(w>0\), one copy of \(w\).
If \(G_Y\) is empty, then \(L_Y=0\), which also covers \(z=1\).
Finally, each indexed link has one chosen block containing
exactly \(\binom{k+a}k\) choices of \(Y\). Counting the pairs
consisting of a link and such a \(Y\) gives
\(L\binom{k+a}k=\sum_Y L_Y\le m\bigl(v\binom st+\binom wt\bigr)\).
\end{claimproof}

Put \(U_n=\binom nu+Kz\binom n{u-1}\) if \(u\ge1\), and \(U_n=1\)
if \(u=0\). Each \(k\)-edge belongs to exactly \(\binom st\) of the
hypergraphs \(H_T\). Summing Claim~\ref{cl:coeff-shadow} over \(T\)
therefore gives \(K\binom st m\le U_n\binom Rt+L\). By
Claim~\ref{cl:coeff-links} and \(\binom Rt\le R^t/t!\),
\[
 \frac{R^t}{n^a}\ge
 \frac{t!\,m}{n^a U_n}
 \left(K\binom st-\frac{v\binom st+\binom wt}{\binom{k+a}{k}}\right).
\]
For \(u\ge1\) the term \(\binom n{u-1}\) is of lower order
than \(\binom nu\). For \(u=0\) we have \(U_n=1\). Thus in both
cases \(m/(n^a U_n)\to u!/k!\), since \(a+u=k\).
Take a minimum-palette coloring at each \(n\), keeping \(s\) fixed.
Since \(Ku!/k!=1/a!\), the first term in the limiting lower bound
is \(t!K\binom st u!/k!=(s)_t/a!=A_s\). Denote the subtracted term by \(D_s\).
Using \(u=k-a\), \(k!\binom{k+a}{k}=(k+a)!/a!\), and \(t!\binom xt=(x)_t\), we obtain
\[
 D_s=\frac{t!\,u!}{k!\binom{k+a}{k}}\left(v\binom st+\binom wt\right)
     =\frac{a!\,(k-a)!}{(k+a)!}\bigl(v(s)_t+(w)_t\bigr).
\]
Here \(v=\lfloor(tz-1)/s\rfloor\) and \(w=(tz-1)\bmod s\) are the
quotient and the least nonnegative remainder from Claim~\ref{cl:coeff-links}.
Thus \((c_s^-)^t\ge A_s-D_s\), including when \(w<t\), in which case
\((w)_t=0\).

Our choice of \(q_s\) gives \(sQ-q_s+1=tz\). The \(k\)-sets obtained
by extending a fixed \((k-1)\)-set in a \(p\)-set show that
\(Q\ge p-k+1=az+1\). Hence \(q_s-s\ge z(sa-t)+1>0\).
We may therefore apply Proposition~\ref{prop:power}, whose proof in
Section~\ref{sec:uniform-matching} is independent of this argument.
Here \((p-k)/(sQ-q_s+1)=az/(tz)=a/t\). The proposition gives
\((c_s^-)^t\ge A_s/z\) and
\((c_s^+)^t\le A_s\). Taking identical lists yields the middle
inequality \(c_s^-\le c_s^+\).

It remains to let \(s\) grow. Partition a set of \(tz-1\) elements into
\(v\) groups of size \(s\) and, if \(w>0\), a group of size \(w\). Counting
\(t\)-subsets contained in one group gives
\(v\binom st+\binom wt\le\binom{tz-1}{t}\). Hence
\(D_s=O_{k,a,t,z}(1)\), while \(A_s\) has order \(s^t\). For large \(s\),
both \((c_s^-)^t\) and \((c_s^+)^t\) lie in \([A_s-D_s,A_s]\) with
\(A_s-D_s\ge A_s/2\). On this interval the derivative of \(x^{1/t}\) is
\(O_{k,a,t}(s^{1-t})\). The mean value theorem now gives the stated
bound for both \(c_s^-\) and \(c_s^+\).
Finally,
\((s)_t=s^t\prod_{i=0}^{t-1}(1-i/s)
=s^t(1-t(t-1)/(2s)+O_t(s^{-2}))\).
Taking the \(t\)th root gives the asserted second term, since the
previous error is \(O(s^{-1})\) when \(t\ge2\).
\end{proof}

For triples on seven vertices this estimate gives an explicit interval.

\begin{corollary}\label{cor:coeff-examples}
For fixed \(s\ge3\), put \(A_s=(s)_3/2\), and set
\(\delta_3=1/10\), \(\delta_4=2/5\), and \(\delta_s=1\) for \(s\ge5\).
The lower and upper limits of \(f_s^{(3)}(n,7,35s-5)/n^{2/3}\) as
\(n\to\infty\) lie in \(\bigl[(A_s-\delta_s)^{1/3},A_s^{1/3}\bigr]\).
The same interval contains the lower and upper limits for the list
parameter. As \(s\to\infty\), each of these four quantities equals
\(2^{-1/3}\bigl(s-1-1/(3(s-1))\bigr)+O(s^{-2})\).
\end{corollary}
\begin{proof}
Take \((k,a,t,z)=(3,2,3,2)\), so \(k-a=1\), \(p=7\), \(Q=35\), and
\(q_s=35s-5\). In the correction term in Theorem~\ref{thm:palette}\textup{(iii)}
the factor \(a!(k-a)!/(k+a)!\) is \(1/60\). Since \((x)_3=6\binom x3\),
the correction is one tenth of the number of triples lying in one group
when five elements are divided into groups of size \(s\) and a possible
smaller group. The group sizes are \(3,2\) for \(s=3\), \(4,1\) for
\(s=4\), and \(5\) for \(s\ge5\). They contribute \(1,4,10\) triples,
respectively, so the correction equals \(\delta_s\).
The lower limit for a common palette and the upper limit for lists
are the two outer bounds for all four quantities, since
\(f_s^{(3)}\le\ell_s^{(3)}\) for each \(n\). This gives the interval.

For the expansion let \(x=s-1\). Then
\(A_s^{1/3}=2^{-1/3}x(1-x^{-2})^{1/3}
=2^{-1/3}(x-1/(3x))+O(x^{-3})\).
Theorem~\ref{thm:palette}\textup{(iii)} bounds the distance from
this root by \(O(s^{-2})\), which yields the stated error.
\end{proof}

For example, with \(s=3\) the lower coefficient is at least
\((29/10)^{1/3}\) and the upper coefficient is at most \(3^{1/3}\).
For a larger value of \(z\), take \((k,a,t,z)=(3,2,3,3)\). For \(s\ge8\)
we have \(p=9\) and \(q_s=84s-8\). The correction in
Theorem~\ref{thm:palette}\textup{(iii)} is then \(\binom83/10=28/5\).

\section{Proof of Theorem~\ref{thm:reduction}}\label{sec:uniform-blocks}

An admissible coloring with \(R\) used colors saves \(sm-R\) colors
relative to giving every occurrence its own color. We first bound
this saving by \(F_{2k}(n;p,h)\). We then start with an extremal
family attaining \(F_{2k}(n;p,h)\) and realize one saving per member.

\begin{proof}
In this proof a block is a \(2k\)-subset of \([n]\). The first
construction gives blocks with indices. The following claim shows
how to pass to an ordinary family of the same size.
\begin{claim}\label{cl:extension-blocks}
For every admissible coloring with \(R\) used colors, there is a family
of \(sm-R\) distinct \(2k\)-sets in which any \(h\) members span more
than \(p\) vertices.
\end{claim}

\begin{claimproof}{cl:extension-blocks}
For each used color \(c\), fix an edge \(e_c\) carrying it. For every
other edge \(e\) carrying \(c\), choose a \(2k\)-set containing
\(e_c\cup e\). Such an extension exists since \(n\ge p\ge2k\).
Index the resulting block by \((c,e)\). A color of multiplicity
\(r_c\) gives \(r_c-1\) indices, so there are \(sm-R\) indexed blocks.

Fix a \(p\)-set \(P\). If it contains \(a_c>0\) indexed blocks of
color \(c\), it contains \(e_c\) and the \(a_c\) distinct edges
that index them. The contribution of \(c\) to \(\rho(E(P))\) is at
least \(a_c\). Thus \(P\) contains at most \(\sum_c(r_c(E(P))-1)_+
=\rho(E(P))\le d\) indexed blocks, counted with their multiplicities.
Equivalently, any \(h=d+1\) distinct indices have union of size at
least \(p+1\). We now use only this union property of the multiset.

If there are at most \(d\) indices, take that many distinct \(2k\)-sets.
There are enough, since even one fixed \((2k-1)\)-set has
\(n-2k+1\ge d\) extensions, and a family of size less than \(h\)
satisfies the union property. Otherwise there are at least \(h\) indices.
If their blocks are distinct, the claim follows. Suppose some \(2k\)-set \(A\)
occurs more than once. When \(d=1\), two copies would already violate
the property, so \(d\ge2\). There are \(2k(n-2k)\) distinct sets
obtained by removing one vertex of \(A\) and inserting one outside it.
At most \(d-2\) are present. Indeed, \(d-1\) distinct such sets and
two copies of \(A\) would give \(h\) indices on at most
\(2k+d-1\le p\) vertices. Since \(p\ge k(d+2)\), we have
\(2k(n-2k)>d-2\). Choose an absent set \(A'\) of this form and use
it to replace one copy of \(A\).

Consider a selection of \(h\) indices after the exchange. Only a
selection using the changed index needs checking. If another selected
index still carries \(A\), the new union contains the entire old one.
Otherwise the other \(d\) indices give blocks \(B_1,\ldots,B_d\),
and in the original multiset a second index carrying \(A\) is available
outside this selection. Put \(U=A\cup\bigcup_{i=1}^d B_i\).
The original union property gives \(|U|\ge p+1\).

Suppose for contradiction that \(|U|=p+1\). For each \(i\), replace
the index of \(B_i\) in the original selection by the spare index of
\(A\). These are still \(h\) distinct indices and their union is
contained in \(U\). It must therefore equal \(U\).
Consequently every vertex of \(U\setminus A\) belongs to at least
two of the \(B_i\). Counting incidences with these \(d\) blocks gives
\(2kd=\sum_i|B_i|\ge2(p+1-2k)\ge2kd+2\), which is impossible.
We conclude that \(|U|\ge p+2\). Replacing \(A\) by \(A'\) removes
at most one vertex from \(U\), leaving at least \(p+1\).
The exchange preserves all \(h\)-fold union bounds. It keeps the
number of indices fixed and increases the number of distinct blocks
by one. After finitely many exchanges all the blocks are distinct.
\end{claimproof}

For a minimum-palette coloring, Claim~\ref{cl:extension-blocks} gives
\(sm-f_s^{(k)}(n,p,sQ-d)\le F_{2k}(n;p,h)\) for every \(s\ge1\).
For \(s=1\) and \(p=k(h+1)\), this increases the lower bound on the
palette size in Chao, Huang and Liu~\cite[Lemma~4.2]{CHL} by \(h-2\).

For the reverse inequality, let \(\mathcal A\) attain \(F_{2k}(n;p,h)\).
It has at least \(d\) members because any \(d\) distinct blocks form
an admissible family. If \(|\mathcal A|=d\), choose \(d+1\) distinct
\(k\)-edges, which exist since \(p\ge k(d+2)\). Give them one common
color and give every other edge its own color.
Use private colors for the remaining \(s-1\) positions on each edge.
The only repeated color contributes exactly \(d\) repetitions globally,
so every \(p\)-set satisfies the local bound. The coloring saves \(d\)
colors as required.

Suppose henceforth that \(|\mathcal A|\ge h\). Form a graph on the
blocks of \(\mathcal A\), with two adjacent when their intersection
has size at least \(k\). In a connected ordering of \(b\) blocks, the
first contributes \(2k\) vertices and each later block at most \(k\).
Their union has size at most \(k(b+1)\). Since \(p\ge k(h+1)\), the
definition of \(H\) gives \(1\le H\le h-1\) and \(2kh-kH\le p\).
If a component contained \(H+1\) blocks in a connected subgraph,
add any \(h-H-1\) other blocks of \(\mathcal A\). Their union would
have at most \(k(H+2)+2k(h-H-1)=2kh-kH\le p\) vertices. This is
impossible, and every component of size larger than \(H\) would
contain such a connected subgraph. Thus each component has at most
\(H\) blocks. Two blocks from different components share no \(k\)-set.

\begin{claim}\label{cl:layers-of-halves}
The blocks of each component can be assigned to at most \(s_0\) layers
and split into two \(k\)-sets so that no half is repeated in a layer.
\end{claim}

\begin{claimproof}{cl:layers-of-halves}
Let the component contain \(a\le H\) blocks. A choice for a block
\(A\) consists of a layer in \([s_0]\) and an unordered partition of
\(A\) into two \(k\)-sets. There are \(s_0 B_k\) choices. Suppose an
earlier block in layer \(\ell\) was split into \(E\) and \(E'\).
If \(A\) contains either half, that half determines exactly one
partition of \(A\) in layer \(\ell\) that is forbidden. It cannot
contain both, since then \(A=E\cup E'\) would be the earlier block.
Each earlier block therefore forbids at most one choice.
If \(a\le s_0 B_k\), at most \(a-1<s_0 B_k\) choices are forbidden at every
step, which proves the claim in this case.

Suppose \(a>s_0 B_k\), and write \(\tau=H-a\). Order the blocks
\(A_1,\ldots,A_a\) so that each after the first meets an earlier one
in at least \(k\) vertices. For \(i\ge2\), let
\(j_i=|A_i\setminus\bigcup_{r<i}A_r|\) and \(\delta_i=k-j_i\).
Both are nonnegative integers. The component spans
\(2k+\sum_{i=2}^a j_i=k(a+1)-\sum_{i=2}^a\delta_i\) vertices.
Adding \(h-a\) other blocks is possible since \(|\mathcal A|\ge h\).
They add at most \(2k(h-a)\) vertices and bring the union to size
at least \(p+1\). Using \(2kh-kH\le p\) gives the bound
\[
 \sum_{i=2}^a\delta_i
 \le k(a+1)+2k(h-a)-p-1
 \le k(\tau+1)-1.
\]
Call a half of \(A_i\) fresh if it contains a vertex that first
appears in \(A_i\) in this ordering. Both halves of \(A_1\) are
fresh. Whenever \(j_i\ge2\), put one new vertex in each half and
complete the partition arbitrarily. Neither half can have been used
earlier, so any layer is available. Consider the fresh halves in
block order, breaking ties within a block arbitrarily. Each has a
vertex absent from all preceding halves, including its disjoint mate.
Consequently at most \(v-k+1\) fresh halves can lie in a given set
of \(v\ge k\) vertices. Indeed the first such half uses \(k\) of
these vertices and each additional one uses at least one more.

It remains to make a choice when the current block has \(j=0\) or
\(j=1\) new vertices. At an earlier block \(A_i\), \(i>1\), the
number of nonfresh halves used is zero for \(j_i\ge2\), one for
\(j_i=1\), and two for \(j_i=0\). In all three cases it is at most
\(2\delta_i/k\). Since the current step contributes \(k-j\) to the
sum of the deficits, the earlier deficits sum to at most
\(k(\tau+1)-1-(k-j)=k\tau+j-1\).

If \(j=0\), then \(\tau\ge1\) and there are at most
\(\lfloor2(k\tau-1)/k\rfloor=2\tau-1\) earlier nonfresh halves
in total. At most \(2k-k+1=k+1\) earlier fresh halves lie in the
current block. If \(j=1\), there are at most \(2\tau\) earlier
nonfresh halves. An earlier fresh half lying in the block must avoid
its new vertex, so it lies in a set of \(2k-1\) old vertices.
There are at most \(k\) such fresh halves.
In either case at most \(k+2\tau\) earlier half occurrences can
forbid a choice, counted across all layers. A half forbids only the
partition that it determines in its own layer. Finally \(a\ge s_0 B_k+1\)
and \(3s_0 B_k\ge2H+k-1\), by the definition of \(s_0\). Hence
\(k+2\tau=k+2H-2a\le k+2H-2s_0 B_k-2\le s_0 B_k-1\).
At least one of the \(s_0 B_k\) choices is available at every step.
Induction completes all the partitions.
\end{claimproof}

Use the same \(s_0\) layers in every component. By
Claim~\ref{cl:layers-of-halves}, no \(k\)-edge is a half twice in
one component and layer. A repeated half from different components
is also impossible, since the corresponding blocks would be
adjacent. In each layer use one fresh color per assigned block on its
two halves, and one private color on each \(k\)-edge that is not a
half in that layer. Use disjoint palettes across layers. This assigns
one color per edge per layer. Since \(s\ge s_0\), private colors fill
the remaining \(s-s_0\) positions on each edge.

Each block now saves exactly one color. Its color repeats on a
\(p\)-set \(P\) precisely when both its halves lie in \(P\), that is,
when the whole block lies in \(P\). Thus \(\rho(E(P))\) is exactly
the number of blocks of \(\mathcal A\) contained in \(P\), which is
at most \(h-1=d\). This coloring uses \(sm-|\mathcal A|\) colors.
Together with Claim~\ref{cl:extension-blocks} this proves the identity.
Its values at \(s\) and \(s_0\) differ by \((s-s_0)m\).

If \(p\ge2kh\), even \(h\) pairwise disjoint blocks span at most
\(p\) vertices, so \(F_{2k}(n;p,h)\le h-1=d\). The opposite
inequality follows by taking any \(d\) distinct blocks. Here \(H=1\)
and \(s_0=1\), since \(3B_k\ge k+1\). The formula therefore holds for all
\(s\ge1\).
\end{proof}

For triples the sufficient condition has a particularly simple form.

\begin{corollary} \label{cor:finite-triples}
Let \(h\ge2\), \(s\ge1\), \(p=3(h+1)\), and \(q=s\binom p3-h+1\).
If \(h\le15s\), then \(f_s^{(3)}(n,p,q)=s\binom n3-F_6(n;p,h)\)
for every \(n\ge p\).
\end{corollary}
\begin{proof}
Set \(k=3\) and \(d=h-1\). A six-set admits
\(B_3=\tfrac12\binom63=10\) complementary partitions. Since \(p=3(h+1)\),
we have \((6h-p)/3=h-1\), so \(H=h-1\) and
\(s_0=\lceil(2(h-1)+3-1)/(3\cdot10)\rceil=\lceil h/15\rceil\).
For integer \(s\), \(h\le15s\) is equivalent to \(s\ge s_0\).
Substituting \(m=\binom n3\) and \(sQ-d=q\) in
Theorem~\ref{thm:reduction} gives the asserted identity for all \(n\ge p\).
\end{proof}

For example, when \(h=30\) and \(p=93\), two layers suffice.
When fewer layers are available, deleting some blocks from an extremal
family gives the following bound on the saving.

\begin{corollary} \label{thm:uniform-bes-transfer}
For \(h\ge2\) and \(n\ge p\ge k(h+1)\), put
\(T=F_{2k}(n;p,h)\) and \(q=sQ-h+1\). For every \(s\ge1\),
the difference \(f_s^{(k)}(n,p,q)-(sm-T)\) lies between zero and
\((h-1)\binom n{k-1}\). More generally, if \(1\le t\le k\) and
\(p\ge(2k-t)h+t\), the upper bound on this difference is
\((h-1)\binom n{t-1}\).
If \(p=k(h+1)\), the error in the asymptotic formula
\[
 f_s^{(k)}(n,p,q)=s\binom nk-c_{k,h}n^k+o_{k,h}(n^k),\qquad
 c_{k,h}=
 \begin{cases}
  \dfrac{2}{k!\left(2\binom{2k}{k}-1\right)},&h\text{ odd},\\[4pt]
  \dfrac{1}{k!\binom{2k}{k}},&h\text{ even},
 \end{cases}
\]
is uniform over all \(s\ge1\).
\end{corollary}

\begin{proof}
Choose an extremal family \(\mathcal A\) of \(T=F_{2k}(n;p,h)\) blocks.
Thus every \(h\) distinct members of \(\mathcal A\) span more than \(p\) vertices.
Claim~\ref{cl:extension-blocks} gives \(f_s^{(k)}(n,p,q)\ge sm-T\).
To bound the difference from above, fix \(1\le t\le k\) with
\(p\ge(2k-t)h+t\), and put \(D=2k-t\). Join two members of
\(\mathcal A\) when they share at least \(t\) vertices. Starting
with one block and adding successive adjacent blocks, a connected
collection of \(j\) blocks spans at most \(2k+D(j-1)=Dj+t\)
vertices. A component with at least \(h\) blocks would therefore
contain \(h\) on at most \(Dh+t\le p\) vertices. All components have
at most \(h-1\) blocks. We use a deletion argument related to that
in Chao, Huang and Liu~\cite[Theorem~2.3]{CHL}.

While possible, remove a connected collection of \(b<h\) blocks
whose union has size at most \(Db+t-1\). Choose a first block and
a \((t-1)\)-subset \(X\) in it as the root of the removed collection.
Order the collection by connected growth starting at that block.
For every \(1\le j\le b\), the first \(j\) blocks cover \(X\) and
span at most \(Dj+t\) vertices. Collections deleted at different
steps have disjoint sets of blocks, even if their vertex sets meet.

Fix a root \(X\). If the removed collections assigned to \(X\) had
at least \(h\) blocks in total, take whole collections up to the first
one that would bring the total to at least \(h\). Take from this
last collection only its first \(j\) blocks, with \(j\) chosen so
that exactly \(h\) blocks are taken. Each whole collection of \(b\)
blocks uses at most \((Db+t-1)-(t-1)=Db\) vertices outside \(X\).
The final \(j\) blocks use at most \(Dj+1\) outside \(X\).
Thus these \(h\) distinct original blocks span at most
\((t-1)+Dh+1\le p\) vertices. This contradiction bounds the number
of deleted blocks per root by \(h-1\), for all collection sizes
combined. The total number deleted is therefore at most
\((h-1)\binom n{t-1}\), also for \(t=1\), when the root is empty.

Order the blocks in each remaining component by connected growth.
A prefix of \(i\) blocks is connected and has \(i<h\).
It spans at most \(Di+t\) vertices, and a smaller union would have
allowed another deletion. It therefore spans exactly \(Di+t\).
Thus every block after the first introduces exactly \(D\ge k\ge2\)
new vertices. Put one new vertex in each half and then complete the
partition of the block. This prevents either half from repeating a
previous half. Distinct components cannot share a half, because a
shared \(k\)-set would contain a \(t\)-set in their intersection.
The surviving blocks can consequently all be realized in a single
layer. If \(b_0\) blocks were deleted, this coloring saves \(T-b_0\)
colors. Using private colors in the other \(s-1\) layers gives
\(f_s^{(k)}(n,p,q)-(sm-T)\le b_0\le(h-1)\binom n{t-1}\).
Taking \(t=k\) gives the first bound for every \(p\ge k(h+1)\),
since then \((2k-t)h+t=k(h+1)\).

When \(p=k(h+1)\), the extremal estimate of Chao, Huang and
Liu~\cite[Theorem~1.1]{CHL} applies with uniformity \(2k\), shadow
size \(k\), and \(h\) forbidden blocks. It gives
\(T=(c_{k,h}+o_{k,h}(1))n^k\). With \(t=k\), the error between
the saving and \(T\) is at most \((h-1)\binom n{k-1}=O_{k,h}(n^{k-1})\),
independently of \(s\). Division by \(n^k\) proves the asserted uniformity.

For graphs at \(p=2(h+1)\), the corresponding quadratic coefficients
are \(1/11\) for odd \(h\) and \(1/12\) for even \(h\)
\cite[Theorem~1.4(ii)]{CFW}. For triples, \(\binom63=20\), so the
two coefficients are \(2/(3!(2\cdot20-1))=1/117\) and
\(1/(3!\cdot20)=1/120\), respectively. For \(s=1\), these leading terms
also follow from \cite[Theorem~1.3]{CHL}.
\end{proof}

At the integer exponents of the extremal problem this error has lower
order than the number of colors saved.

\begin{corollary} \label{cor:uniform-saving-powers}
Fix integers \(k\ge3\), \(h\ge2\), and \(1\le t\le k\).
Put \(p=(2k-t)h+t\) and \(q=sQ-h+1\).
For \(t\ge2\), uniformly over all positive integers \(s\), we have
\[
 sm-f_s^{(k)}(n,p,q)=
 \begin{cases}
 \displaystyle\left(\frac{2}{t!(2\binom{2k}{t}-1)}+o(1)\right)n^t,
       &h\text{ odd},\\[6pt]
 \displaystyle\left(\frac{1}{t!\binom{2k}{t}}+o(1)\right)n^t,
       &h\text{ even}.
 \end{cases}
\]
For triples with \(p=14\) and \(h=3\), this gives
\(f_s^{(3)}(n,14,364s-2)=s\binom n3-(1/29+o(1))n^2\).
When \(t=1\) and \(p=(2k-1)h+1\), the number of colors saved is
\(\frac{h-1}{(2k-1)(h-1)+1}\,n+O_{k,h}(1)\), uniformly in \(s\).
\end{corollary}
\begin{proof}
For \(2\le t\le k\), we have \(2k>t\) and \(2k\ge4\).
Theorem~1.1 of Chao, Huang and Liu~\cite{CHL} therefore gives
the limit of \(F_{2k}(n;(2k-t)h+t,h)/n^t\) for both parities of \(h\).
By Corollary~\ref{thm:uniform-bes-transfer}, the saving differs from
this extremal number by at most \((h-1)\binom n{t-1}\).
After division by \(n^t\) this difference tends to zero uniformly in
\(s\), giving the two stated coefficients. For \(k=h=3\) and \(t=2\),
we have \(p=(6-2)3+2=14\), \(Q=364\), and the odd coefficient is
\(2/(2!(2\binom62-1))=1/29\).

Now take \(t=1\), put \(D=2k-1\), and write
\(\alpha=(h-1)/(D(h-1)+1)\). The linear coefficient of the extremal
number is recorded in~\cite[Introduction]{CHL}. For the bounded error,
apply the preceding deletion with the empty root. It removes at most
\(h-1\) blocks. Each surviving component with \(b\) blocks uses exactly
\(Db+1\) vertices, and \(1\le b\le h-1\). Since
\(b/(Db+1)\le\alpha\) and distinct components are vertex-disjoint,
their total size is at most \(\alpha n\). Thus
\(F_{2k}(n;p,h)\le\alpha n+h-1\).

For the lower bound, take \(\lfloor n/(D(h-1)+1)\rfloor\)
vertex-disjoint copies of a family of \(h-1\) blocks through a
single vertex, disjoint outside that vertex. Any \(h\) chosen blocks
meet \(c\ge2\) copies. If \(b_i\) blocks lie in copy \(i\), they
use \(Db_i+1\) vertices there. Their total union has \(Dh+c>Dh+1=p\)
vertices. This construction has at least \(\alpha n-(h-1)\) blocks,
so \(F_{2k}(n;p,h)=\alpha n+O_h(1)\). The saving is within \(h-1\)
of this value for every \(s\), again by Corollary~\ref{thm:uniform-bes-transfer}.
\end{proof}

When \(h=3\), Theorem~\ref{thm:reduction} gives
\(s\binom n3-f_s^{(3)}(n,p,s\binom p3-2)=F_6(n;p,3)\) for every
\(n\ge p\ge12\) and \(s\ge1\), since \(H\le2\). Thus the coefficients
\(1/117\) at \(p=12\) and \(1/29\) at \(p=14\) come directly from the
corresponding extremal numbers in \cite[Theorem~1.1]{CHL}.

\section{The power criterion for fixed local parameters}\label{sec:uniform-matching}
We return to the power bound of Erd\H{o}s and Gy\'arf\'as~\cite{EG}.
For graph set colorings, Chen, Fan and Wang~\cite[Theorem~1.1]{CFW}
showed that every critical exponent has the form \(1/t\) or \(2/t\), with
\(1\le t\le s\). In a \(k\)-uniform hypergraph, if two edges meet in
\(k-j\) vertices, the second adds \(j\) vertices to the first. These
values of \(j\) account for the possible numerators in the hypergraph
criterion.

For \(s<q\le sQ\) put \(b=sQ-q+1\) and \(\gamma=(p-k)/b\).
Call the exponent critical when the power upper bound is sharp up to
a constant factor. Write
\(\mathcal E_s^{(k)}=\{j/u:1\le j\le k,\ 1\le u\le s,\ j,u\in\mathbb Z\}\).
In lowest terms, \(\gamma=a/t\) belongs to this set precisely when
\(a\le k\) and \(t\le s\).

\begin{proposition} \label{prop:power}
Fix \(p>k\ge3\), \(s\ge1\), and \(s<q\le sQ\). If
\(\gamma\notin\mathcal E_s^{(k)}\), then both \(f_s^{(k)}(n,p,q)\)
and \(\ell_s^{(k)}(n,p,q)\) are
\(O_{k,p,q,s}\bigl(n^\gamma(\log n)^{-1/b}\bigr)\).
If \(\gamma\in\mathcal E_s^{(k)}\), write \(\gamma=a/t\) in lowest terms
and put \(z=(p-k)/a\). Then \(z\) is a positive integer and
\[
 \left(\frac{(s)_t}{a!\,z}\right)^{1/t}
 \le \liminf_{n\to\infty}\frac{f_s^{(k)}(n,p,q)}{n^{a/t}}
 \le \limsup_{n\to\infty}\frac{\ell_s^{(k)}(n,p,q)}{n^{a/t}}
 \le \left(\frac{(s)_t}{a!}\right)^{1/t}.
\]
Thus the critical exponents are exactly the members of
\(\mathcal E_s^{(k)}\) that arise as \((p-k)/b\), for both common
palettes and lists. At such an exponent put \(A_s=(s)_t/a!\).
There is a \(\sigma=\sigma(k,p,s,q)>0\) such that
\(\ell_s^{(k)}(n,p,q)\le A_s^{1/t}n^{a/t}+O_{k,p,s,q}(n^{a/t-\sigma})\).
If \(p=k+a\), then both \(f_s^{(k)}(n,p,q)\) and
\(\ell_s^{(k)}(n,p,q)\) equal \(A_s^{1/t}n^{a/t}+O_{k,p,s,q}(n^{a/t-\sigma})\).
\end{proposition}

The proof follows the forbidden-submatching method of Delcourt and
Postle~\cite{DP}, used by Bennett, Delcourt, Li and Postle~\cite{BDLP}
for logarithmic improvements and by Chen, Fan and Wang~\cite{CFW}
for graph set colorings. For \(k\)-edges we impose a separate overlap
constraint for every intersection size occurring in the pattern.

\begin{proof}
We prove the list upper bound for an arbitrary simple \(k\)-uniform
hypergraph \(G\) on \(n\) vertices. The assertion is immediate if
\(E(G)=\varnothing\), so assume \(G\) has an edge. Let \(F\) have
\(p>k\) vertices and \(e(F)\ge2\) edges. For integers \(s<q\le s\,e(F)\),
put \(b_F=s\,e(F)-q+1\) and \(\gamma_F=(p-k)/b_F\).
Let \(J(F)\) consist of the increments
\(|e'\setminus e|=k-|e\cap e'|\) for distinct edges \(e,e'\) of \(F\).
Write \(\mathcal I(F)=\{j\in J(F):j/\gamma_F\in\{1,\ldots,s\}\}\).
These are precisely the increments for which \(j/\gamma_F\) is a
possible positive integer size for the intersection of two labels.

\begin{claim}\label{cl:uniform-list}
For fixed \(F,s,q\), uniformly over simple \(k\)-uniform hypergraphs
\(G\) on \(n\) vertices,
\begin{align*}
 \ell_s(G,F,q)&=O_{F,s,q}\bigl(n^{\gamma_F}(\log n)^{-1/b_F}\bigr)
       &&\text{if }\mathcal I(F)=\varnothing,\\
 \ell_s(G,F,q)&\le C_Fn^{\gamma_F}+O_{F,s,q}(n^{\gamma_F-\sigma})
       &&\text{if }\mathcal I(F)\ne\varnothing,
\end{align*}
where, in the second case, \(\sigma=\sigma(F,s,q)>0\) and
\(C_F=\max_{j\in \mathcal I(F)}\bigl((s)_{j/\gamma_F}/j!\bigr)^{\gamma_F/j}\).
\end{claim}

\begin{claimproof}{cl:uniform-list}
We encode a choice of one label per edge of \(G\) as a matching,
and exclude the small submatchings which would violate the union
condition. For \(k<v\le p\), set \(\tau_v=\lceil(v-k)/\gamma_F\rceil\).
In particular \(\tau_p=b_F\). For \(j\in J(F)\), put
\(h_j=\tau_{k+j}=\lceil j/\gamma_F\rceil\).
The auxiliary hypergraph constructed below has rank at most
\(r_0=2+\sum_{j\in J(F):\,h_j\le s}\binom{k}{k-j}\binom{s}{h_j}\),
and the excluded submatchings have size at most \(e(F)\). These are
fixed integers. Take \(\beta_0=1/[4s(p-k)]\in(0,1)\), and let
\(\eta>0\) be the constant for these ranks and this exponent in
Delcourt and Postle~\cite[Theorem~1.16]{DP}.
Set \(\sigma=\tfrac14\min\{1,\gamma_F,s\gamma_F\eta\}\) and
\(\varepsilon_n=n^{-\sigma}\). It suffices to consider sufficiently large \(n\). Larger lists can
be trimmed, so take an arbitrary assignment of lists of size
\[
 R=\begin{cases}
 \lceil C_0 n^{\gamma_F}(\log n)^{-1/b_F}\rceil,&\mathcal I(F)=\varnothing,\\
 \lceil(1+\varepsilon_n)C_Fn^{\gamma_F}\rceil,&\mathcal I(F)\ne\varnothing,
 \end{cases}
\]
where \(C_0\) is a sufficiently large constant in the first case.
Construct a bipartite auxiliary hypergraph \(\mathcal G\) with one part
\(A=E(G)\), and let \(D_A=\binom Rs\) be the number of labels available
at each vertex of \(A\). For each \(e\in E(G)\)
and \(S\in\binom{L_e}{s}\), introduce an auxiliary edge
\((e,S)\) containing \(e\) and a vertex private to this choice.
For each \(j\in J(F)\) with \(h_j\le s\), include in \((e,S)\) all
vertices \((X,T)\) with \(X\in\binom e{k-j}\) and \(T\in\binom S{h_j}\).
The private vertices and the vertices \((X,T)\) form the other part.
Thus every auxiliary edge contains exactly one vertex of \(A\) and has
size at most \(r_0\). A matching can choose at most one label for each
\(e\in E(G)\), and a matching covering \(A\) chooses exactly one.

For a matching \(K\) in \(\mathcal G\), let \(v(K)\) count the
vertices in the union of its underlying edges of \(G\), and let
\(\rho(K)=s|K|-|\bigcup_{(e,S)\in K}S|\).
Define a configuration hypergraph \(\mathcal H\) on \(E(\mathcal G)\).
Its edges are the inclusion-minimal matchings \(K\) of size at least
two whose underlying edges embed in \(F\) and for which
\(\rho(K)\ge\tau_{v(K)}\).

In fact \(\mathcal H\) has no edge of size two. For a pair whose
underlying edges \(e,e'\) embed in \(F\), let \(j=|e'\setminus e|\),
so \(|e\cup e'|=k+j\) and \(j\in J(F)\). Its repetitions are just
the colors common to its two labels, and the threshold is \(h_j\).
If \(h_j>s\), their intersection is too small. If \(h_j\le s\) and
the two labels share an \(h_j\)-set \(T\), their auxiliary edges
both contain \((e\cap e',T)\), so the pair cannot be a matching.
Thus every edge of \(\mathcal H\) has size between three and \(e(F)\).

The cited theorem gives a matching covering \(A\) and containing no
member of \(\mathcal H\) if the following bounds hold for a sufficiently
large integer \(D\). Every vertex of \(A\) must have degree at least
\((1+D^{-\eta})D\), and every vertex outside \(A\) degree at most \(D\).
The maximum pair codegree of \(\mathcal G\) must be at most
\(D^{1-\beta_0}\). For configurations the bounds are
\[
 \Delta_i(\mathcal H)\le\eta D^{i-1}\log D\quad(2\le i\le e(F)),
 \qquad
 \Delta_{i,l}(\mathcal H)\le D^{i-l-\beta_0}\quad(2\le l<i\le e(F)).
\]
Here \(\Delta_i\) counts \(i\)-edge configurations through one fixed
auxiliary edge, maximized over that edge, and \(\Delta_{i,l}\) is
the corresponding maximum over \(l\) fixed auxiliary edges.
The theorem also bounds the common \(2\)-degree of \(\mathcal H\)
and the \(2\)-codegree of \(\mathcal G\) with \(\mathcal H\).
Both count incidences involving configurations of size two and
are zero here. If \(e(F)=2\), the configuration hypergraph is empty,
so all its degree requirements are automatic.

Every vertex \(e\in A\) has degree \(D_A\), one edge per possible label.
For a vertex \((X,T)\) with \(|X|=k-j\), at most
\(\binom{n-k+j}{j}\) edges \(e\) of \(G\) contain \(X\).
For each such \(e\), the number of possible labels containing \(T\)
is zero if \(T\not\subseteq L_e\), and otherwise is
\(\binom{R-h_j}{s-h_j}\). Dividing by \(D_A\), we obtain
\(\deg_{\mathcal G}((X,T))/D_A\le\binom{n-k+j}{j}(s)_{h_j}/(R)_{h_j}\).

First suppose \(\mathcal I(F)=\varnothing\). For every index with
\(h_j\le s\) we have \(\gamma_F h_j>j\), so the degree ratio is
\(O(n^{j-\gamma_F h_j}(\log n)^{h_j/b_F})=o(1)\). Thus
\(D=\lfloor D_A/2\rfloor\) bounds all degrees outside \(A\) for large
\(n\), including the degree-one private vertices. On \(A\) the
degree \(D_A\) then exceeds \((1+D^{-\eta})D\).

Now suppose \(\mathcal I(F)\ne\varnothing\). Each index outside
\(\mathcal I(F)\) with \(h_j\le s\) again gives degree \(o(D_A)\).
For \(j\in\mathcal I(F)\),
put \(h=h_j=j/\gamma_F\). Expanding the binomial coefficient and the
falling factorial for fixed \(j,h\) yields, uniformly over these vertices,
\[
 \frac{\deg_{\mathcal G}\bigl((X,T)\bigr)}{D_A}
 \le\frac{(s)_h}{j!C_F^h}(1+\varepsilon_n)^{-h}
          \bigl(1+O(n^{-1}+n^{-\gamma_F})\bigr)
 \le 1-\varepsilon_n/2
\]
for sufficiently large \(n\). The leading factor is at most one
by the definition of \(C_F\), and \(n^{-1}+n^{-\gamma_F}=o(\varepsilon_n)\).
Take \(D=\lfloor(1-\varepsilon_n/4)D_A\rfloor\). The gap between
\((1-\varepsilon_n/2)D_A\) and \(D\) is positive for large \(n\),
since \(D_A\varepsilon_n\to\infty\). In this case
\(D_A=\Theta(n^{s\gamma_F})\), and \(\sigma<s\gamma_F\eta\) gives
\(D^{-\eta}=o(\varepsilon_n)\). Thus the degree \(D_A\) on \(A\)
is at least \((1+D^{-\eta})D\), and all degrees outside \(A\) are
at most \(D\). In both choices of \(D\), we have
\(D=\Theta(D_A)=n^{s\gamma_F+o(1)}\) and hence
\(D^{-\beta_0}=n^{-1/(4b_F)+o(1)}\).

Next consider the codegree of two distinct vertices \((X,T)\) and
\((X',T')\). An edge counted in it must contain \(X\cup X'\) in
its underlying \(k\)-edge and \(T\cup T'\) in its label. Write
\(x=|X\cup X'|\) and \(y=|T\cup T'|\). The count is zero if
\(x>k\) or \(y>s\). Otherwise its ratio to \(D_A\) is
\(O(n^{k-x}R^{-y})\), by the preceding binomial count with
\(X\cup X'\) and \(T\cup T'\) prescribed.

For indices \(j<j'\), we have \(x\ge k-j\), \(y\ge h_{j'}\), and
\(\gamma_F h_{j'}\ge j'\ge j+1\). Thus the ratio is
\(O(n^{-1}(\log n)^{O(1)})\).
For equal indices \(j\), if \(X\ne X'\) then \(x\ge k-j+1\).
If \(T\ne T'\) then \(y\ge h_j+1\). Either condition reduces
the baseline \(O(n^jR^{-h_j})\) by a factor \(n^{-1}\) or \(R^{-1}\),
respectively. A pair consisting of \((X,T)\) and a vertex in \(A\)
has ratio \(O(R^{-h_j})\), since its underlying edge is fixed.
Two distinct vertices of \(A\) have codegree zero. A pair containing
a private vertex has codegree at most one.
Since \(b_F\ge1\), \(\gamma_F=(p-k)/b_F\ge1/b_F\), and
\(j-\gamma_F h_j\le0\), all the ratios are
\(O(n^{-1/b_F}(\log n)^{O(1)})=o(D^{-\beta_0})\).
As \(D_A=\Theta(D)\), this proves the required codegree bound.

To bound \(\Delta_i(\mathcal H)\), fix one auxiliary edge \((e,S)\).
For a configuration of size \(i\) with \(v\) underlying vertices,
there are \(O(n^{v-k})\) choices for the vertices outside \(e\).
Once these are fixed, the \(i\) underlying edges can be specified in
a bounded number of ways. Temporarily order the \(s\) entries in each
label, and record which of the \(si\) entries are equal. There are
only a bounded number of such equality patterns since \(i\le e(F)\) and
\(s\) is fixed. The configuration uses at most \(si-\tau_v\)
distinct colors, of which the \(s\) on \(e\) are already fixed.
For each of the remaining distinct colors, its first occurrence lies
on a specified edge and its list gives at most \(R\) choices. Any
ordering of the prescribed colors costs at most the constant \(s!\).
This count works even if the lists have an arbitrarily large union.
Using \(D=\Theta(R^s)\), we obtain, for \(3\le i\le e(F)\),
\[
 \frac{\Delta_i(\mathcal H)}{D^{i-1}}
 \le C_1\sum_{v=k+1}^p n^{v-k}R^{-\tau_v}.
\]
The constant \(C_1\) depends only on \(F,s,q\) and can be taken
independent of \(C_0\) in the case \(D=\lfloor D_A/2\rfloor\).
If \(\mathcal I(F)\ne\varnothing\), every summand is bounded because
\(\gamma_F\tau_v\ge v-k\), so the right side is eventually at most
\(\eta\log D\). If \(\mathcal I(F)=\varnothing\) and \(\gamma_F\tau_v>v-k\),
the negative power of \(n\) dominates the logarithmic factor.
At equality the summand is at most
\(C_0^{-\tau_v}(\log n)^{(v-k)/(p-k)}\).
It is \(o(\log n)\) for \(v<p\). At \(v=p\) it is at most
\(C_0^{-b_F}\log n\). Since \(\log D\sim s\gamma_F\log n\), we may
choose \(C_0\) once so that \(C_1C_0^{-b_F}<\eta s\gamma_F/2\).
This proves all the required bounds on \(\Delta_i\).

Finally, prescribe \(l\) auxiliary edges, \(2\le l<i\).
If they do not lie in any size-\(i\) configuration there is nothing to
count. Otherwise they form a matching whose underlying edges span some
\(w\) vertices and embed in \(F\). They form a proper subset of a
minimal configuration, so they have at most \(\tau_w-1\) repetitions.
A completion on \(v\) underlying vertices has at least \(\tau_v\)
repetitions. Of the \(s(i-l)\) added color occurrences, at least
\(\tau_v-\tau_w+1\) therefore do not introduce a new color.
If this leaves a negative upper bound on the number of new colors,
no such completion exists. Otherwise the equality-pattern count with
the \(l\) labels fixed gives
\[
 \frac{\Delta_{i,l}(\mathcal H)}{D^{i-l}}
 \le C_2\max_{k<w\le p}\ \sum_{v=w}^p
             n^{v-w}R^{-(\tau_v-\tau_w+1)} .
\]
Indeed the sum for an individual prescribed matching uses its own
\(w\), and the constants are uniform over the finitely many values of \(w\).

The rational number \((w-k)/\gamma_F=b_F(w-k)/(p-k)\) has denominator
dividing \(p-k\). Its distance above \(\tau_w-1\) is at least
\(1/(p-k)\), including when it is an integer. Since
\(\tau_v\ge(v-k)/\gamma_F\), we have
\(\gamma_F(\tau_v-\tau_w+1)\ge v-w+\gamma_F/(p-k)=v-w+1/b_F\).
Each summand is \(O(n^{-1/b_F}(\log n)^{O(1)})\) in either choice of \(R\).
The right side is therefore \(o(D^{-\beta_0})\), as required.

All the hypotheses of the matching theorem now hold. The resulting
matching covers \(A\) and so selects exactly one label for every edge
of \(G\). If a copy of \(F\) used fewer than \(q\) colors, its \(e(F)\)
chosen labels would have at least \(s\,e(F)-q+1=b_F\) repetitions on a union
of \(v\le p\) underlying vertices. Since \(\tau_v\le\tau_p=b_F\), its
matching would contain a minimal forbidden submatching, contrary to the
choice of the matching. The labels are therefore admissible. If
\(\mathcal I(F)\ne\varnothing\), rounding \(R\) up costs at most one, which is
absorbed by \(O(n^{\gamma_F-\sigma})\) since \(\sigma<\gamma_F\).
\end{claimproof}

Now take \(F=K_p^{(k)}\). Here \(e(F)=Q\), \(b_F=b\), and
\(\gamma_F=\gamma\). Two distinct \(k\)-sets can differ by \(j\)
vertices precisely when \(1\le j\le k\) and \(k+j\le p\). For the
converse, choose their \(k-j\) common vertices and two disjoint
\(j\)-sets outside them. Thus \(J(F)=\{1,\ldots,\min(k,p-k)\}\).
If \(\mathcal I(F)\ne\varnothing\), some \(j\) in this range satisfies
\(\gamma=j/i\) with \(1\le i\le s\). It follows immediately that
\(\gamma\notin\mathcal E_s^{(k)}\) implies \(\mathcal I(F)=\varnothing\),
giving the asserted logarithmic saving by Claim~\ref{cl:uniform-list}.

If \(\gamma=a/t\) belongs to \(\mathcal E_s^{(k)}\) in lowest terms,
then \(a\le k\) and \(t\le s\). From \(t(p-k)=ab\) and
\(\gcd(a,t)=1\) we get \(a\mid(p-k)\). Hence
\(z=(p-k)/a\) is a positive integer, \(b=tz\), and
\(a\in J(F)\). Since \(a/\gamma=t\), we have \(a\in \mathcal I(F)\).
For every other \(j\in \mathcal I(F)\), integrality of \(j/\gamma=jt/a\)
implies \(j=\nu a\) and \(j/\gamma=\nu t\le s\).
Grouping the falling factorial into \(\nu\) consecutive blocks gives
\((s)_{\nu t}\le(s)_t^\nu\). Also \((\nu a)!\ge(a!)^\nu\), by grouping
its factors into blocks of length \(a\).
After taking the \(1/(\nu t)\) power these inequalities show that
the maximum defining \(C_F\) is attained at \(j=a\), with
\(C_F=A_s^{1/t}\).

For the converse bound, consider any admissible coloring with \(R\) used
colors. Fix a \((k-a)\)-set \(X\). There are \(\binom{n-k+a}{a}\) edges
containing \(X\), and at most \(z\) of their labels can contain any one \(t\)-set \(T\)
of colors. Indeed \(z+1\) such edges would span at most
\((k-a)+a(z+1)=p\) vertices, and each color of \(T\) would repeat
at least \(z\) times there. This gives \(tz=b\) repetitions where
only \(b-1\) are allowed. The argument includes \(a=k\), when
\(X=\varnothing\). Each of the edges contributes \(\binom st\)
pairs \((e,T)\) to this count, and the \(R\)-color palette offers
\(\binom Rt\) possible \(T\). Hence
\(\binom st\binom{n-k+a}{a}\le z\binom Rt\).
Using \(t!\binom Rt\le R^t\), dividing by \(n^a\), and taking the
lower limit gives \((s)_t/(a!z)\) as a lower bound for the \(t\)th
power of the lower coefficient. Taking identical lists transfers this
bound to the list parameter. Its positivity proves sharpness in the
exceptional case. Outside that case the logarithmic factor tends to
zero, so the power bound is not sharp up to a constant factor.

If \(p=k+a\), then \(z=1\) and the same finite count gives
\(R^t\ge(s)_t\binom{n-k+a}{a}\).
As \(\binom{n-k+a}{a}=n^a/a!+O_{k,p}(n^{a-1})\), taking \(t\)th
roots gives \(R\ge A_s^{1/t}n^{a/t}-O_{k,p,s,q}(n^{a/t-1})\).
Combine this with \(f_s^{(k)}\le\ell_s^{(k)}\) and the list upper
bound. Because \(\sigma<1\), the larger error \(O(n^{a/t-\sigma})\)
covers both bounds.
\end{proof}

For \(3\)-uniform hypergraphs, a critical exponent written in lowest
terms can have numerator \(3\).

\begin{corollary} \label{cor:triple-power}
Fix integers \(p\ge4\), \(s\ge1\) and \(s<q\le s\binom p3\).
Put \(b=s\binom p3-q+1\), \(\gamma=(p-3)/b\), and
\(\mathcal E_s^{(3)}=\{j/u:1\le j\le3,\ 1\le u\le s,\ j,u\in\mathbb Z\}\).
If \(\gamma\notin\mathcal E_s^{(3)}\), then
\(f_s^{(3)}(n,p,q)=O_{p,q,s}\bigl(n^\gamma(\log n)^{-1/b}\bigr)\).
If \(\gamma\in\mathcal E_s^{(3)}\), write \(\gamma=a/t\) in lowest terms and
let \(z=(p-3)/a\). Then \(z\) is a positive integer and
\[
 \left(\frac{(s)_t}{a!\,z}\right)^{1/t}
 \le \liminf_{n\to\infty}\frac{f_s^{(3)}(n,p,q)}{n^{a/t}}
 \le \limsup_{n\to\infty}\frac{f_s^{(3)}(n,p,q)}{n^{a/t}}
 \le \left(\frac{(s)_t}{a!}\right)^{1/t}.
\]
In particular, \(f_s^{(3)}(n,p,q)=\Theta_{p,q,s}(n^\gamma)\) in this case.
\end{corollary}
\begin{proof}
Set \(k=3\) in Proposition~\ref{prop:power}. Then
\((p-k)/b=(p-3)/b=\gamma\), and the exceptional set of that proposition
is exactly \(\mathcal E_s^{(3)}\).
Outside this set the proposition gives the displayed logarithmic
improvement. Inside it, \(a\mid(p-3)\), giving the integer \(z\)
and the displayed lower bound. For the upper bound on the common palette,
use \(f_s^{(3)}(n,p,q)\le\ell_s^{(3)}(n,p,q)\) for each \(n\).
Since \(t\le s\), the lower coefficient is positive, and the two
bounds give the asserted order of growth.
\end{proof}

For triples the exponent \(3/2\) lies outside the graph exceptional
set for every \(s\). It already appears if every six vertices are
allowed just one repetition. The same example also illustrates why
the fixed-\(s\) and joint limits must be distinguished.

\begin{corollary}\label{prop:two-regimes}
For fixed \(s\ge2\), we have
\(f_s^{(3)}(n,6,20s-1)\sim\sqrt{s(s-1)/6}\,n^{3/2}\) as \(n\to\infty\).
For finite \(n\ge6\), put \(L_n=\binom{n-3}{3}\).
If \(s\ge\min\{L_n,\lceil L_n/10\rceil+1\}\), then
\(f_s^{(3)}(n,6,20s-1)=s\binom n3-\binom n6\).
\end{corollary}
\begin{proof}
With \(p=6\), \(k=3\), and \(q=20s-1\), we have \(Q=20\),
\(b=sQ-q+1=2\), and \(\gamma=3/2\).
Thus \(a=3,t=2,z=1\). For fixed \(s\ge2\) the lower and upper
coefficients in Proposition~\ref{prop:power} coincide and equal
\(((s)_2/3!)^{1/2}=\sqrt{s(s-1)/6}\), proving the first assertion.

For a given \(n\), count pairs consisting of a triple and a six-set
containing it. This gives \(\binom n3 L_n=20\binom n6\), so with
\(d=1\) the average load \(2W/m\) in Theorem~\ref{thm:palette}\textup{(i)}
equals \(L_n/10\). The theorem gives the identity whenever
\(s\ge\lceil L_n/10\rceil+1\).
A direct construction also works for \(s\ge L_n\). Choose any
partition of each six-set into two triples and give the two triples
a color private to that pair. A triple belongs to only \(L_n\)
six-sets, so these assignments fit. Fill its remaining positions
with private colors. A six-set contains a repeated color exactly
from the pair chosen for that set. There are \(\binom n6\) such
colors, each saving one, and the finite lower bound \(sm-W\) proves
optimality. Either sufficient condition gives the threshold in the
statement. For \(n>6\), the necessary capacity bound is
\(s\ge\lceil L_n/10\rceil\). For \(n=6\), \(L_n=1\) and the direct
construction applies to every \(s\ge1\).
\end{proof}

For certain critical exponents \(\frac{a}{t}\), we strengthen the lower
bound in Proposition~\ref{prop:power} by applying Brown--Erd\H{o}s--S\'os
estimates to the family of edges whose labels contain a prescribed set
of \(t\) colors.

\begin{corollary} \label{thm:parity-sharp}
Suppose \(\gamma=a/t\) is critical and in lowest terms. Put
\(z=(p-k)/a\), \(u=k-a\), \(h=z+1\), \(K=\binom ku\), and
\(A_s=(s)_t/a!\). Suppose first that \(u\ge2\). Set
\(\theta=1/K\) if \(h\) is even and \(k\ge4\), and
\(\theta=2/(2K-1)\) otherwise. For every \(n\ge p\),
\[
 \bigl(f_s^{(k)}(n,p,q)\bigr)^t
 \ge \frac{(s)_t\binom nk}
             {\theta\binom nu+z^2\binom n{u-1}}.
\]
Thus \(\liminf_{n\to\infty}f_s^{(k)}(n,p,q)/n^{a/t}\) is at least
\(\bigl(A_s(1-1/(2K))\bigr)^{1/t}\) for either parity of \(h\).
If also \(h\) is even and \(k\ge4\), both \(f_s^{(k)}(n,p,q)\) and
\(\ell_s^{(k)}(n,p,q)\) equal \(A_s^{1/t}n^{a/t}+O_{k,p,s,q}(n^{a/t-\sigma})\)
for some \(\sigma>0\).

When \(u=1\), the lower coefficient is at least \(\bigl(A_s(az+1)/(kz)\bigr)^{1/t}\).
All these lower bounds also hold for the list parameter.
\end{corollary}

\begin{proof}
Take an admissible coloring with a common palette of \(R\) colors.
For a fixed \(t\)-set \(T\) of colors, let \(H_T\) consist of the
\(k\)-edges carrying every color of \(T\). Any \(h=z+1\) of these
edges give at least \(t(h-1)=b\) repetitions, so their union has
more than \(p=ah+u\) vertices. Thus \(e(H_T)\le F_k(n;p,h)\).
Each \(k\)-edge belongs to exactly \(\binom st\) of the families \(H_T\), whence
\(\binom st\binom nk=\sum_T e(H_T)\le\binom Rt F_k(n;p,h)\).
Multiplying by \(t!\) gives \(R^t F_k(n;p,h)\ge(s)_t\binom nk\).

For \(u\ge2\), we have \(k>u\) and \(p=(k-u)h+u\).
These are the integer-exponent parameters of Chao, Huang and
Liu~\cite{CHL}, with uniformity \(k\), shadow size \(u\), and \(h\)
forbidden edges. Their Theorem~2.3 deletes at most
\((h-1)^2\binom n{u-1}=z^2\binom n{u-1}\) edges to obtain a family
to which their Theorem~2.4 applies. The latter bounds the remaining
size by \(2\binom nu/(2K-1)\). For \(k\ge4\) and even \(h\), their
Theorem~2.6 improves this remaining size to \(\binom nu/K\).
It follows that \(F_k(n;p,h)\le\theta\binom nu+z^2\binom n{u-1}\), and
substitution in the double count proves the finite estimate.

Since \(\binom nk/\binom nu=(u!/k!)n^a(1+O(n^{-1}))\), the
\(t\)th power of the lower coefficient is at least
\((s)_t u!/(k!\theta)\). For \(\theta=2/(2K-1)\) this is
\(A_s(1-1/(2K))\), using \(Ku!/k!=1/a!\). The smaller value
\(\theta=1/K\) gives \(A_s\) and, by the same finite estimate,
\(R\ge A_s^{1/t}n^{a/t}-O(n^{a/t-1})\). Proposition~\ref{prop:power}
provides the matching list upper bound with error \(O(n^{a/t-\sigma})\).
For \(h=2\) we have \(z=1\), and the endpoint assertion of that
proposition also covers \((k,u)=(3,2)\).

It remains to consider \(u=1\), so \(a=k-1\) and \(p=ah+1\).
Take a \(k\)-uniform family attaining \(F_k(n;p,h)\), and join two edges
when they meet. A connected family of \(j\) edges uses at most
\(k+(j-1)(k-1)=aj+1\) vertices. Thus each component has at most
\(h-1=z\) edges. Consider all components in which \(e\) edges use
at most \(ae\) vertices. If together they contained at least \(h\)
edges, we could take whole such components and then a connected
prefix of a final component to reach exactly \(h\).
The whole components use at most \(a\) vertices per edge, and a
prefix of \(j\) edges uses at most \(aj+1\) vertices.
The resulting \(h\) edges would span at most \(ah+1=p\) vertices.
These components therefore account for at most \(h-1\) edges.

Each of the other components has \(e\le z\) edges on exactly
\(ae+1\) vertices. As \(e/(ae+1)\le z/(az+1)\) and distinct
components have disjoint vertex sets, we obtain
\(F_k(n;p,h)\le zn/(az+1)+h-1\). The double count now gives
\(\liminf R^t/n^a\ge(s)_t(az+1)/(k!z)
=A_s(az+1)/(kz)\) for minimum-palette colorings.
Taking \(t\)th roots yields the last coefficient. Each lower
bound transfers to lists by taking all lists identical.
\end{proof}

For triples with \(a=1\), \(u=2\) and \(h=4\) or \(6\), two known extremal
values improve the general sparse-hypergraph lower bound. Glock, Joos,
Kim, K\"uhn, Lichev and Pikhurko~\cite[Theorem~1.2]{GJKKLP} determined
\(F_3(n;6,4)\sim(7/36)n^2\). Glock, Kim, Lichev, Pikhurko and
Sun~\cite[Theorem~1.3]{GKLPS} proved \(F_3(n;8,6)\sim(61/330)n^2\).
In the preceding double count \(\binom n3\sim n^3/6\). The corresponding
constant ratios are \((1/6)/(7/36)=6/7\) and \((1/6)/(61/330)=55/61\).
Thus, for each fixed \(s\ge t\ge1\),
\begin{align*}
 \liminf_{n\to\infty}
 \frac{f_s^{(3)}(n,6,20s-3t+1)}{n^{1/t}}
 &\ge\left(\tfrac67(s)_t\right)^{1/t},\\*
 \liminf_{n\to\infty}
 \frac{f_s^{(3)}(n,8,56s-5t+1)}{n^{1/t}}
 &\ge\left(\tfrac{55}{61}(s)_t\right)^{1/t}.
\end{align*}
The list parameters satisfy the same lower bounds.

For example, take \(k=4\), \(p=7\), and fix \(s\ge1\). With \(q=35s-2\)
we have \(a=t=1\), \(z=3\), and \(Q=35\), so
\(f_s^{(4)}(n,7,35s-2)\sim sn\).
For a nonintegral exponent, take \(k=4\), \(p=10\), and fix \(s\ge3\).
With \(q=210s-8\) we have \(a=2\), \(t=3\), and \(z=3\), giving
\(f_s^{(4)}(n,10,210s-8)\sim\bigl((s)_3/2\bigr)^{1/3}n^{2/3}\).
In both examples the same asymptotic formula holds for the minimum list size.

\medskip
\noindent\textit{AI use.} OpenAI Codex was used to explore arguments
for the palette size and color multiplicities, to develop and revise
proofs, and to check applications of cited results.

\end{document}